\documentclass[11pt,a4paper]{amsart}
\usepackage[top=30mm,bottom=30mm,left=27mm,right=27mm]{geometry}
\usepackage[colorlinks=true,citecolor=blue]{hyperref}
\usepackage[T1]{fontenc}
\usepackage{lmodern}
\usepackage{amssymb}
\usepackage{amsthm}

\usepackage{enumerate}
\usepackage{verbatim}

\usepackage{amsmath}
\usepackage{microtype}
\usepackage{needspace}

\allowdisplaybreaks[1]

\DeclareMathAlphabet{\mathcal}{OMS}{cmsy}{m}{n}
\SetMathAlphabet{\mathcal}{bold}{OMS}{cmsy}{b}{n}

\theoremstyle{plain}
\newtheorem{thm}{Theorem}[section]
\newtheorem{lemma}[thm]{Lemma}
\newtheorem{corollary}[thm]{Corollary}

\theoremstyle{definition}
\newtheorem{defn}[thm]{Definition}
\newtheorem{exam}[thm]{Example}
\newtheorem{exam*}[thm]{Example}

\numberwithin{equation}{section}

\newcommand{\Z}{\mathbb Z}
\newcommand{\N}{\mathbb N}
\newcommand{\Eav}{\mathop{\mathbb E}}
\newcommand{\ind}{\mathbf 1}
\newcommand{\cube}[1]{\mathopen{[\![}#1\mathclose{]\!]}}

\begin{document}
	\title[Generalized polynomial ergodic averages]
	{Norm convergence of\\ generalized polynomial ergodic averages}
	\author{Zhuowei Liu}
	\date{\today}
	\address[Z. Liu]{School of Mathematics (Zhuhai), Sun Yat-sen University,
		Zhuhai, Guangdong, 519000, P.R. China}
	\email{liuzhw55@mail2.sysu.edu.cn}
	
	\begin{abstract}
		We prove that multiple generalized polynomial ergodic averages, arising from measure-preserving actions of finitely generated virtually nilpotent groups on a probability space, always converge in the $L^2$ norm, with the limit being independent of the choice of F\o lner sequence in $\mathbb{N}$. This result generalizes Walsh's theorem on the convergence of polynomial ergodic averages and resolves the convergence problem for generalized polynomial ergodic averages in the case of commuting transformations.	
		We also prove nilsequence approximation of bounded step for the
		associated correlations and characterize universal bounded weights
		by convergence of averages against nilsequences.
		For finitely generated virtually solvable groups, the above ergodic averages converge for every measure-preserving action if and only if the group is virtually nilpotent.
	\end{abstract}
	
	\maketitle
	
	\section{Introduction}\label{sec:intro}
	
	The study of multiple ergodic averages originated from Furstenberg's
	ergodic proof of Szemer\'edi's theorem \cite{Furstenberg1977}. For
	polynomial iterates, Walsh \cite{Walsh} proved norm convergence
	for nilpotent group actions. We consider the corresponding problem when
	integer-part operations are allowed in the iterates.

	A \emph{generalized polynomial} is obtained from $n$ and real constants
	through a finite number of addition, multiplication, and integer-part operations.
	Examples include $n\lfloor\alpha n\rfloor$ and
	$\lfloor\beta n\lfloor\alpha n\rfloor\rfloor$, where
	$\alpha,\beta\in\mathbb R$. The class is closed under composition.
	Integer parts also occur when nilmanifold orbits are expressed in
	coordinates in a fundamental domain \cite{BL}. These two features
	motivate studying generalized polynomials as iteration times.
	
	For commuting invertible measure-preserving transformations,
	Koutsogiannis \cite[Theorem~1.3]{Kouts} proved norm convergence for
	integer parts of ordinary real polynomials. Frantzikinakis \cite[\S5.2.1, Problem~14]{F}, referring to earlier work
	of Bergelson \cite[\S4]{BergICM}, asks whether multiple ergodic averages
	along arbitrary integer-valued generalized polynomials converge in $L^2$
	for commuting transformations. Kuca \cite[\S3.4, Problem~5]{K}
	restates the question for a single transformation.
	We prove convergence for arbitrary integer-valued generalized
	polynomials in finitely generated virtually nilpotent groups.
	
	Throughout this paper, let $(X,\mathcal X,\mu)$ be a probability space
	and let $T=(T_g)_{g\in G}$ be a measure-preserving action of a group $G$
	on $X$. Thus $T_{1_G}=\operatorname{id}_X$,
	$T_gT_h=T_{gh}$ and $\mu(T_g^{-1}E)=\mu(E)$ for $E\in\mathcal X$.
	We use the Koopman operators $U_g f=f\circ T_{g^{-1}}$, $\N=\{1,2,\ldots\}$ and
	$\Eav_{n\in B}v(n)=|B|^{-1}\sum_{n\in B}v(n)$ for nonempty finite $B$.
	
	\begin{thm}\label{thm:main}
		Let $G$ be a finitely generated group with a nilpotent subgroup of
		finite index, and let $T$ be a measure-preserving $G$-action on
		$(X,\mathcal X,\mu)$. For $1\le i\le\ell$, let
		\begin{equation}\label{eq:word}
			g_i(n)=a_{i,1}^{p_{i,1}(n)}\cdots a_{i,m_i}^{p_{i,m_i}(n)},
			\qquad a_{i,j}\in G,
		\end{equation}
		where $\ell,m_1,\ldots,m_\ell\ge1$ and the $p_{i,j}:\N\to\Z$ are
		generalized polynomials. For $f_1,\ldots,f_\ell\in L^\infty(\mu)$
		and a generalized polynomial $w:\N\to\{0,1\}$, put
		$F(n)=w(n)\prod_{i=1}^\ell U_{g_i(n)}f_i$.
		Then there exists $F_\infty\in L^2(\mu)$ such that, for every F\o lner
		sequence $\Phi$ in $\N$,
		\begin{equation}\label{eq:norm}
			\lim_{N\to\infty}\left\|\Eav_{n\in\Phi_N}F(n)-F_\infty\right\|_2=0.
		\end{equation}
		In particular,
		\[
		\lim_{H\to\infty}\sup_{a\in\N}
		\left\|\frac{1}{H}\sum_{n=a}^{a+H-1}F(n)-F_\infty\right\|_2=0 .
		\]
	\end{thm}
	
	For commuting invertible measure-preserving transformations
	$S_1,\ldots,S_\ell$ and integer-valued generalized polynomials
	$p_1,\ldots,p_\ell$, take $G=\Z^\ell$,
	$T_{\mathbf m}=S_1^{-m_1}\cdots S_\ell^{-m_\ell}$, $w=1$ and
	$g_i(n)=p_i(n)\mathbf e_i$, where $\mathbf e_i$ is the $i$th standard
	basis vector. The resulting averages are
	\[
	\Eav_{n\in\Phi_N}(f_1\circ S_1^{p_1(n)})\cdots
	(f_\ell\circ S_\ell^{p_\ell(n)}).
	\]
	Taking $\Phi_N=[N]=\{1,\ldots,N\}$ answers Frantzikinakis's problem
	\cite[\S5.2.1, Problem~14]{F}. Taking all $S_i$ equal and
	$p_i=\lfloor a_i\rfloor$ answers Kuca's single-transformation question
	\cite[\S3.4, Problem~5]{K}, for real generalized polynomials $a_i$.
	The theorem also covers arbitrary nilpotent groups by restricting
	the action to the subgroup generated by the finitely many elements
	$a_{i,j}$.
	
	Generalized polynomial iterations may not satisfy the global difference identity used by Walsh's finite-complexity induction. We develop a local form of
	Walsh induction, in which the upper bound on the number of required reductions does not depend on the shift parameter. Using a two-index Cauchy criterion, we handle weights derived from the product of shifted indicator functions over a restricted domain. Combining these two parts, we obtain the norm convergence of the corresponding multiple ergodic average.
	
	\subsection{Related work on convergence and generalized polynomials}
	
	For a single transformation, Bergelson \cite{Bergelson1987} proved
	polynomial convergence under weak mixing, and Furstenberg and Weiss
	\cite{FW1996} treated the pair $n,n^2$ without a weak mixing
	assumption. Host and Kra \cite{HKstructure2005} and Ziegler \cite{Ziegler2007}
	identified characteristic factors for multiple ergodic averages
	along arithmetic progressions. For polynomial iterates, Host and Kra
	\cite{HKpolynomial2005} proved convergence for totally ergodic systems,
	and Leibman \cite{Leibman2005convergence} obtained convergence for
	general systems.
	
	For several commuting transformations, Conze and Lesigne \cite{CL1984}
	proved convergence of the double linear average. Frantzikinakis and Kra \cite{FK2005}
	proved linear convergence under additional ergodicity hypotheses, and
	Tao \cite{Tao2008} established it for arbitrary commuting transformations;
	other proofs appear in \cite{Austin2010,Host2009,Towsner2009}.
	Chu, Frantzikinakis and Host \cite{CFH2011} proved $L^2$ convergence
	for polynomial iterates of distinct degrees. Recently, Kosz, Mirek, Peluse,
	Wan and Wright \cite{KMPWW} proved almost everywhere convergence
	of these averages over $[N]$.
	For nilpotent groups, Leibman \cite{Leibman1998} proved polynomial
	multiple recurrence. Bergelson and Leibman \cite{BL2002} proved
	double linear convergence and posed the general polynomial problem. Walsh \cite[Theorems~1.1 and~5.1]{Walsh} proved the norm-convergence assertion, including averages along F\o lner sequences in several
	variables. Zorin-Kranich \cite{ZK2016} extended Walsh's method to
	polynomial maps from locally compact amenable groups
	into nilpotent groups of measure-preserving transformations.
	
	Recently, Koutsogiannis, Kuca and Sun
	\cite[Theorems~1.5 and~1.6]{KKS2026} proved Host--Kra seminorm
	estimates for two-step nilpotent actions and nonconstant
	polynomials of distinct degrees. If each transformation is
	totally ergodic, the limit equals
	$\prod_{i=1}^{\ell}\int_X f_i\,d\mu$.
	They conjectured the same formula for arbitrary nilpotent actions
	and polynomials independent modulo constants, under the same
	ergodicity assumption \cite[Conjecture~1.7]{KKS2026}.
	For a topological joint transitivity theorem for polynomial iterates
	of nilpotent group actions, see Huang, Shao and Ye \cite{HSY2019}.
	
	The distribution and recurrence properties of generalized polynomials
	have also been  extensively studied. H\aa land \cite{Haland1993}
	proved equidistribution results under independence conditions on the
	coefficients. Bergelson and H\aa land \cite{BH1996} studied sets of
	recurrence generated by generalized polynomials, and Bergelson,
	H\aa land Knutson and McCutcheon \cite{BHM2006} established IP-recurrence
	results for suitable classes of generalized polynomials. Bergelson and McCutcheon \cite{BMGP} proved a multiple recurrence result in which the iteration exponents are adjusted by subtracting a constant. These results connect
	generalized polynomial configurations with extensions of Szemer\'edi's
	theorem; see also \cite[\S4]{BergICM}.
	
	The connection with nilpotent dynamics is made precise by Bergelson
	and Leibman \cite{BL}: every bounded generalized polynomial is a
	piecewise polynomial function evaluated along an orbit on a compact
	nilmanifold. Leibman \cite{Lcanonical2012} developed canonical forms
	and a method for determining limiting distributions. By the spectral
	theorem, the distribution results give strong convergence for a single
	word in commuting unitary operators \cite[Corollary~0.28]{BL}.
	Multiple products of functions require a further argument.
	
	Bergelson, Leibman and Son \cite{BLS2016} gave joint ergodicity criteria
	for generalized linear functions, which are formed using addition,
	multiplication by constants and repeated integer parts.
	Koutsogiannis's theorem for integer parts of ordinary real polynomials
	also includes nilsequence approximation of correlations
	\cite[Theorem~1.1]{Kouts}. The two conclusions were conjectured there
	for arbitrary integer-valued generalized polynomials
	\cite[p.~1528]{Kouts}. In the single-transformation setting, Kuca
	\cite[\S3.4, Problem~5]{K} observed that even the two-term convergence
	problem for weakly mixing transformations remained open.
	
	\subsection{Correlation sequences and universal weights}
	
	We next describe the correlations associated with the averages.
	A \emph{basic $k$-step nilsequence} is a sequence $\xi(n)=F(R^ny)$,
	$n\in\Z$, where $R$ is a left translation on a  nilmanifold
	$Y=\mathcal G/\Lambda$, $y\in Y$ and $F$ is a continuous function on $Y$. Here $\mathcal G$
	is a nilpotent Lie group of class at most $k$ and $\Lambda$ is a
	discrete cocompact subgroup.  $R$ is called a \emph{nilrotation}. A
	\emph{$k$-step nilsequence} is a uniform limit of basic $k$-step
	nilsequences \cite[Definition~1.2]{HKseq}.
	A zero-step nilsequence is defined as a constant sequence.

	For one ergodic transformation, Bergelson, Host and Kra
	\cite[Theorem~1.9]{BHK} decomposed arithmetic-progression correlations
	into a nilsequence and an error of zero uniform mean absolute value.
	Leibman extended the decomposition to polynomial iterates
	\cite[Theorem~3.1]{Lpoly}, and later to several parameters without
	ergodicity \cite[Theorem~5.2]{Lnil}. For commuting transformations,
	Frantzikinakis \cite[Theorems~1.1 and~1.2]{Fcorr} obtained nilsequence
	approximations with arbitrarily small uniform mean-square error and
	explained the extension to actions of nilpotent groups \cite[\S2.5]{Fcorr}.
	Frantzikinakis and Host \cite{FH} treated several parameters. For commuting transformations, Donoso, Ferr\'e Moragues, Koutsogiannis
	and Sun \cite[Theorem~2.2]{DFKS2024} proved a nil plus null decomposition
	for polynomial correlations under finitely many ergodicity assumptions,
	and Frantzikinakis and Kuca \cite[Theorem~2.17]{FK2025} proved such a
	decomposition for pairwise independent polynomials. Recently, Andreevski and
	Hern\'andez \cite[Theorem~1.1]{AH2026} obtained a decomposition into a
	uniform limit of basic nilsequences and an error of zero uniform mean
	square for
	ordinary polynomial maps in nilpotent groups. With integer parts, such a decomposition can fail even for a
	circle rotation and the exponent $\lfloor\sqrt2\,n\rfloor$
	\cite[Example~7]{KLMR}. 
	The next result in this paper shows that the corresponding generalized polynomial-correlated sequences can be approximated by nilsequences, with the error being arbitrarily small.

	We use the \emph{formal degree} of a generalized polynomial expression
	to bound that step. Constants have degree zero, $d(n)=1$, and
	\[
	d(P+Q)=\max\{d(P),d(Q)\},\qquad d(PQ)=d(P)+d(Q),\qquad
	d(\lfloor P\rfloor)=d(P).
	\]
	These recursive rules follow the degree conventions for
	bracket expressions in
	\cite[Definitions~2.1 and~2.7]{Tointon}. Whenever we bound the formal
	degree of an exponent by $D$, we require that the exponent admit an
	expression $P$ with $d(P)\le D$.
	
	\begin{thm}\label{thm:nilapprox}
		For integers $\ell,s\ge1$ and $D\ge0$ there is an integer
		$k=k(\ell,D,s)\ge0$ with the following property. Let $G$ be
		a finitely generated group with a nilpotent subgroup of finite
		index and class at most $s$, and let $T$ be a measure-preserving
		$G$-action on $(X,\mathcal X,\mu)$. Let $g_1,\ldots,g_\ell$ be
		maps as in \eqref{eq:word} whose exponents admit expressions of
		formal degree at most $D$. Let $f_0,\ldots,f_\ell\in L^\infty(\mu)$
		with $\|f_i\|_\infty\le1$ for $0\le i\le\ell$.
		\begin{enumerate}
			\item[\textup{(i)}] For every $\varepsilon>0$ there is a decomposition
			\[
			a(n):=\int_X f_0\prod_{i=1}^{\ell}U_{g_i(n)}f_i\,d\mu
			=\mathcal N_\varepsilon(n)+e_\varepsilon(n),
			\qquad n\in\N,
			\]
			where $\mathcal N_\varepsilon$ is a basic $k$-step nilsequence with
			$\|\mathcal N_\varepsilon\|_\infty\le1$, and
			$e_\varepsilon:\N\to\mathbb C$ is a bounded sequence satisfying
			\[
			\lim_{J\to\infty}\Eav_{n\in\Phi_J}|e_\varepsilon(n)|^2
			=\lim_{N-M\to\infty}\frac{1}{N-M}
			\sum_{n=M}^{N-1}|e_\varepsilon(n)|^2
			\le\varepsilon
			\]
			for every F\o lner sequence $\Phi$ in $\N$.
			\item[\textup{(ii)}] For every basic nilsequence $\xi$ of finite step,
			there exists a number $L_\xi\ge0$ such that, for every F\o lner
			sequence $\Phi=(\Phi_N)_{N\ge1}$ in $\N$,
			\[
			\lim_{N\to\infty}\frac{1}{|\Phi_N|}
			\sum_{n\in\Phi_N}|a(n)-\xi(n)|^2=L_\xi .
			\]
		\end{enumerate}
	\end{thm}
	
	Theorems~\ref{thm:main} and~\ref{thm:nilapprox} give the two conclusions
	of Koutsogiannis's conjecture \cite[p.~1528]{Kouts}. Indeed, for commuting transformations $S_1,\ldots,S_d$, set
	$T_{\mathbf r}=S_1^{-r_1}\cdots S_d^{-r_d}$,
	$g_j(n)=(p_{1,j}(n),\ldots,p_{d,j}(n))$.
	The step $k$ in Theorem~\ref{thm:nilapprox} depends only on
	$\ell,D,s$.
	
	The correlation approximation also identifies the bounded sequences
	that can be used as weights for all the averages under consideration.
	Frantzikinakis and Host \cite[Theorem~2.2 and Proposition~2.3]{FH}
	characterized such weights for ordinary polynomial averages of
	commuting transformations by testing against nilsequences. We extend this characterization to generalized polynomial averages
	for finitely generated virtually nilpotent group actions.

	\begin{thm}\label{thm:goodweights}
		For a bounded sequence $w:\N\to\mathbb C$, the following conditions are equivalent.
		\begin{enumerate}
			\item[\textup{(i)}] For every basic nilsequence $\xi$ of finite step, the averages
			$\Eav_{n\in\Phi_N}w(n)\xi(n)$ converge to the same limit
			for every F\o lner sequence $\Phi$ in $\N$.
			\item[\textup{(ii)}] For every measure-preserving action of a finitely
			generated virtually nilpotent group $G$ on a probability space
			$(X,\mathcal X,\mu)$, every
			family of maps $g_1,\ldots,g_\ell$ as in \eqref{eq:word}, and all
			$f_1,\ldots,f_\ell\in L^\infty(\mu)$, the averages
			\[
			\Eav_{n\in\Phi_N}w(n)\prod_{i=1}^{\ell}U_{g_i(n)}f_i
			\]
			converge in $L^2(\mu)$ to the same limit for every F\o lner sequence
			$\Phi$ in $\N$.
			\item[\textup{(iii)}] For every invertible measure-preserving
			transformation $S$ of a probability space $(X,\mathcal X,\mu)$,
			every $m\ge1$, all $c_1,\ldots,c_m\in\Z$, and all
			$f_0,\ldots,f_m\in L^\infty(\mu)$, the averages
			\[
			\Eav_{n\in\Phi_N}w(n)
			\int_X f_0\prod_{j=1}^m(f_j\circ S^{c_jn})\,d\mu
			\]
			converge to the same limit for every F\o lner sequence $\Phi$ in $\N$.
		\end{enumerate}
	\end{thm}
	
	\subsection{The group hypothesis}
	Finally, we will explain the scope of application of the group hypothesis. For finitely generated virtually solvable groups, being virtually nilpotent is a necessary condition for the aforementioned averages to converge for every action. If a group is not virtually nilpotent, one can construct counterexamples—where the averages fail to converge—using only two linear iterations.
	A group is \emph{virtually solvable}
	if it has a solvable subgroup of finite index. The following
	classification combines Theorem~\ref{thm:main} with the counterexamples
	of Bergelson and Leibman \cite{BLfailure} and the growth theorems of
	Milnor and Wolf \cite{Milnor,Wolf}.
	
	\begin{thm}\label{thm:class}
		Let $G$ be a finitely generated virtually solvable group. Then the following
		conditions are equivalent.
		\begin{enumerate}
			\item $G$ has a nilpotent subgroup of finite index.
			\item For every measure-preserving $G$-action on a probability space
			$(X,\mathcal X,\mu)$, every family of maps
			$g_1,\ldots,g_\ell:\N\to G$ of the form \eqref{eq:word},
			and all $f_1,\ldots,f_\ell\in L^\infty(\mu)$,
			the averages $\Eav_{n\in[N]}\prod_{i=1}^\ell U_{g_i(n)}f_i$
			converge in $L^2(\mu)$.
			\item For any such action, any $a,b\in G$ and  $E\in\mathcal X$,
			the averages $\Eav_{n\in[N]}\mu(T_{a^n}E\cap T_{b^n}E)$ converge.
		\end{enumerate}
	\end{thm}
	
	\subsection{Overview of the proof}
	The proof of Theorem ~\ref{thm:main} combines Walsh's algebraic reduction 
	\cite[\S3--\S4]{Walsh} with a Cauchy criterion that allows the domain and weights to change simultaneously during induction.

	To explain the local structure used in the proof, consider
	$p(n)=\lfloor\alpha n\rfloor$. Although the first-order difference of $p$ is not necessarily constant, if for every $n\in C$,
	the fractional part $\{\alpha n\}$ lies within a fixed interval of length $1/4$,
	then for any $n,n+h,n+k,n+h+k\in C$, we have
	\[
	p(n+h+k)-p(n+h)-p(n+k)+p(n)=0.
	\]
	More generally, let $p_1,\ldots,p_m$ be generalized polynomial
	expressions of formal degree at most $D$. Following Tointon
	\cite[Proposition~3.3]{Tointon}, we construct in Section~\ref{sec:weights}
	a finite partition of $\Z$ such that every $(D+1)$-fold difference
	of each $p_i$ vanishes whenever all vertices of the corresponding
	cube lie in the same cell.
	The proof makes direct use of these local identities.
	
	After refining the partition, on each cell $C$, we can write
	$g_i(n)=g_{i,C}(n)c_{i,C}$
	where $g_{i,C}$ takes values in a fixed nilpotent subgroup $H$, and $c_{i,C}\in G$ is a constant. By replacing $f_i$ with $U_{c_{i,C}}f_i$, the problem can be reduced to an $H$-action.
	Section~\ref{sec:filtered} places these maps into a degree filtration that is stable under restriction and multiplication, with the property that each differentiation operation lowers the filtration level.
	The resulting Walsh induction reduces to the identity mapping after a finite number of steps.
	The upper bound of the reduction order depends only on the number of maps, the formal degree, and the nilpotent class, and is independent of the shifts.
	
	Each reduction step replaces the current domain $E$ with $E \cap (E - h)$
	and introduces the product of the indicator functions of the sets shifted by $h$.
	Consequently, the average at the end of the reduction process is a scalar average
	of these products multiplied by a bounded function independent of $n$. Using the nilsystem representation of bounded generalized
	polynomials \cite[Theorem~A(ii)]{BL}, Section~\ref{sec:weights} proves that these scalar averages satisfy a two-index Cauchy condition, where the shifts are allowed to vary with the second index.
	Following Tao's external Cauchy approach~\cite{Tao}, in Section ~\ref{sec:descent} we prove that if the averages after reduction satisfy this condition, then the original averages also satisfy it.
	Applying backward induction then yields Theorem \ref{thm:main}.
	Combining this convergence result with the  group-theoretic results cited above,
	leads to Theorem \ref{thm:class}.

	The remaining results are proved in Section~\ref{sec:multipliers}.
	An additional estimate controls the uniform seminorm of the numerical weights after they are restricted to the partitioned cells.
	By combining the scalar estimates derived from the reduction step with the convergence results for cases where the weights are basic nilsequences,
	one can verify the conditions of the Frantzikinakis–Host approximation criterion
	\cite[Theorem~3.10]{FH}, thereby proving
	Theorem~\ref{thm:nilapprox}.
	Finally, convergence on the product system $X\times X$ allows for the reduction of weighted Cauchy estimates—for any given error tolerance—to a finite number of  correlation sequences.
	Approximating these correlation sequences by nilsequences then yields
	Theorem~\ref{thm:goodweights}.
	
	\subsection*{AI-use disclosure}
	AI-assisted tools were used to review the initial draft of this paper to identify missing assumptions, incomplete proofs, and errors in mathematical reasoning and exposition. These tools were also used to assist with literature searches and to summarize relevant literature. The author has independently verified all mathematical arguments and takes full responsibility for the correctness and content of the paper.
	
	\subsection*{Acknowledgments}
	The author is grateful to his advisor, Professor  Siming Tu,
	for introducing him to the subject and for providing
	continued guidance, support, and encouragement.

	\section{Preliminaries}\label{sec:weights}
	
	In this section, we fix notation and present the results on generalized polynomials,
	nilsystems, and weights needed below.

	\subsection{Groups, actions and averages}\label{sec:conventions}
	
	We write $\N=\{1,2,\ldots\}$ and $[H]=\{1,\ldots,H\}$ for $H\in\N$. For $a,H\in\N$, put $I(a,H)=\{a,a+1,\ldots,a+H-1\}$.
	The symbol $\triangle$ denotes symmetric difference of sets.
	Write $\{x\}=x-\lfloor x\rfloor$, $\mathbb T=\mathbb R/\Z$ and
	$e(x)=\exp(2\pi\mathrm i x)$. 
	
	For a group $G$, denote the identity by $1_G$ and put
	$[a,b]=aba^{-1}b^{-1}$ for $a,b\in G$. For subgroups $A,B\le G$, set
	$[A,B]=\langle[a,b]:a\in A,\ b\in B\rangle$. The lower central series
	is defined by $\gamma_1(G)=G$ and
	$\gamma_{j+1}(G)=[\gamma_j(G),G]$ for $j\ge1$.
	The group $G$ is \emph{nilpotent of class at most $s$} if
	$\gamma_{s+1}(G)=\{1_G\}$, where $s\ge0$ is an integer. It is \emph{nilpotent} if such an $s$ exists.
	A group is \emph{virtually nilpotent} if it has
	a nilpotent subgroup of finite index. The derived series is
	$G^{(0)}=G$, $G^{(j+1)}=[G^{(j)},G^{(j)}]$ for $j\ge0$.
	The group is \emph{solvable} if $G^{(r)}=\{1_G\}$ for some $r\ge0$.

	Let $(X,\mathcal X,\mu)$ be a probability space. A measurable $G$-action is a family
	$T=(T_g)_{g\in G}$ of measurable maps $T_g:X\to X$ satisfying
	$T_{1_G}=\operatorname{id}_X$ and $T_g\circ T_h=T_{gh}$ for all $g,h\in G$.
	Thus $T_g^{-1}=T_{g^{-1}}$ is measurable. We call $\mu$
	\emph{$T$-invariant}, and $T$ \emph{measure-preserving}, if
	$\mu(T_g^{-1}A)=\mu(A)$ for every $g\in G$ and $A\in\mathcal X$.
	An invariant measure $\mu$, or the system $(X,\mathcal X,\mu,T)$,
	is \emph{ergodic} if $\mu(A)\in\{0,1\}$ whenever $A\in\mathcal X$
	and $\mu(T_g^{-1}A\triangle A)=0$ for every $g\in G$.
	An invertible measure-preserving map $S$ with measurable inverse
	defines the $\Z$-action $T_n=S^n$.
	
	Functions on probability spaces are complex-valued unless stated
	otherwise. We use $\|\cdot\|_2$ for the $L^2(\mu)$ norm,
	$\|\cdot\|_\infty$ for the essential supremum norm on $L^\infty(\mu)$,
	and $\langle u,v\rangle=\int_Xu\overline v\,d\mu$ for the inner product.
	For scalar sequences and continuous functions on compact spaces,
	$\|\cdot\|_\infty$ denotes the supremum norm. Equalities in $L^p(\mu)$
	are understood almost everywhere; Borel functions in orbit formulas
	are specified pointwise, with boundedness in the supremum norm.
	
	The Koopman operators $U_gf=f\circ T_{g^{-1}}$ are unitary on $L^2(\mu)$,
	with $U_gU_h=U_{gh}$ and $U_g^*=U_{g^{-1}}$.
	Write $\ind_A$ for the indicator of a set $A$; then
	$U_g\ind_A=\ind_{T_gA}$ for $A\in\mathcal X$.
	
	A \emph{factor map} from a $G$-system $(Y,\mathcal Y,\nu,S)$ to
	$(X,\mathcal X,\mu,T)$ is a measurable map $\pi:Y\to X$ such that
	$\pi_*\nu=\mu$ and $\pi\circ S_g=T_g\circ\pi$ $\nu$-almost everywhere
	for every $g\in G$. Here $\pi_*\nu(A)=\nu(\pi^{-1}A)$ for $A\in\mathcal X$.
	
	For $B\subseteq\Z$ and $h\in\Z$, put $B+h=\{n+h:n\in B\}$.
	For a nonempty finite set $B$, write
	$\Eav_{n\in B}v(n)=|B|^{-1}\sum_{n\in B}v(n)$.
	A F\o lner sequence $\Phi=(\Phi_N)_{N\ge1}$ in $\N$ consists of
	nonempty finite subsets of $\N$ such that
	\begin{equation*}
		\lim_{N\to\infty}\frac{|(\Phi_N+h)\triangle\Phi_N|}{|\Phi_N|}=0\quad
		\text{for any } h\in\Z.
	\end{equation*}
	Here the sets in the symmetric difference are viewed as subsets of $\Z$
	\cite[\S2.1.3]{FH}.

	\subsection{Generalized polynomials and local degree}\label{sec:cube}
	Let $p:\N\to\Z$ and $w:\N\to\{0,1\}$ be generalized polynomials
	represented by expressions $P$ and $W$. Extend $p,w$ to $\Z$,
	using the same notation, by
	$p(n)=\lfloor P(n)\rfloor$, $w(n)=\lfloor W(n)\rfloor-2\lfloor W(n)/2\rfloor$.
	These extensions preserve the values on $\N$ and the formal degrees.
	
	Let $q:\Z\to\mathbb R$ be a generalized polynomial represented by
	a fixed expression $Q$. Set $d(q)=d(Q)$, where $d(Q)$ is the formal
	degree defined in the introduction. The \emph{bracket components}
	of $Q$ are
	$\{v:\lfloor v\rfloor\text{ occurs in }Q\}$.
	For example, if $Q=\lfloor\beta n\lfloor\alpha n\rfloor\rfloor$,
	the bracket components are
	$\alpha n$ and $\beta n\lfloor\alpha n\rfloor$.
	
	For $k\ge1$, write $\cube{k}=\{0,1\}^k$ and $X^{\cube{k}}=\{(x_\epsilon)_{\epsilon\in\cube{k}}:
	x_\epsilon\in X\}$, as in \cite[Ch.~6]{HKbook}. For $\epsilon\in\cube{k}$ and
	$\mathbf h=(h_1,\ldots,h_k)\in\Z^k$, put $|\epsilon|=\sum_i\epsilon_i$ and $\epsilon\cdot\mathbf h=\sum_i\epsilon_i h_i$.
	For $S\subseteq\Z$, set
	\[
	\mathcal Q_k(S)=\{(n,\mathbf h)\in\Z\times\Z^k:
	n+\epsilon\cdot\mathbf h\in S\text{ for every }\epsilon\in\cube{k}\}.
	\]
	For $p:S\to\mathbb R$ and $h\in\Z$, write
	$\nabla_h p(n)=p(n+h)-p(n)$ when $n,n+h\in S$.
	Let $d\ge0$ be an integer. Following \cite[Definition~1.3]{Tointon}, we say that $p$ is
	\emph{locally polynomial of degree at most $d$ on $S$}, written $\deg_Sp\le d$,
	if for all $(n,\mathbf h)\in\mathcal Q_{d+1}(S)$,
	\[
	\nabla_{h_{d+1}}\cdots\nabla_{h_1}p(n)
	=\sum_{\epsilon\in\cube{d+1}}(-1)^{d+1-|\epsilon|}
	p(n+\epsilon\cdot\mathbf h)=0.
	\]
	Unlike the formal degree, $\deg_Sp$ depends only on the values of $p$ on $S$.
	In particular, $\deg_Sp\le0$ means that $p$ is constant on $S$.
	
	Fix $(n,\mathbf h)\in\mathcal Q_k(S)$. For $I\subseteq[k]$, write
	$h_I=\sum_{i\in I}h_i$, with $h_\varnothing=0$, and define
	$c_J=c_J(n,\mathbf h):=\sum_{I\subseteq J}(-1)^{|J|-|I|}p(n+h_I)$ for any $J\subseteq[k]$.
	In particular, each $c_J$ is an integer if $p$ is integer-valued.
	For $\epsilon\in\{0,1\}^k$, put $K=\{i\in[k]:\epsilon_i=1\}$.
	By inclusion--exclusion,
	\[
	p(n+\epsilon\cdot\mathbf h)
	=p(n+h_K)
	=\sum_{J\subseteq K}c_J
	=\sum_{J\subseteq[k]}c_J\prod_{j\in J}\epsilon_j.
	\]
	
	Now suppose $\deg_S p\le d$. Let $J=\{j_1,\ldots,j_r\}$ with $r>d$
	and put $A=\{j_1,\ldots,j_{d+1}\}$. For every $B\subseteq J\setminus A$, we have
	$\{n+h_B+h_I : I\subseteq A\}\subseteq S$.
	Then
	\[
	(\nabla_{h_{j_{d+1}}}\cdots\nabla_{h_{j_1}}p)(n+h_B)=0.
	\]
	Taking the remaining $r-d-1$ differences gives
	$c_J=(\nabla_{h_{j_r}}\cdots\nabla_{h_{j_1}}p)(n)=0$.
	Thus, if $\deg_S p\le d$, then $c_J=0$ for every $J$ with $|J|>d$.
	Hence, for all $(n,\mathbf h)\in\mathcal Q_k(S)$,
	\begin{equation}\label{eq:local-cube-expansion}
		p(n+\epsilon\cdot\mathbf h)
		=\sum_{J\subseteq[k]}c_J\prod_{j\in J}\epsilon_j
		=\sum_{\substack{J\subseteq[k]\\ |J|\le d}}
		c_J\prod_{j\in J}\epsilon_j
		\qquad\text{for every }\epsilon\in\{0,1\}^k.
	\end{equation}

	The following lemma is a version of Tointon's local polynomiality
	result \cite[Proposition~3.3]{Tointon} for the ordinary floor
	function on $\Z$. We use a single partition for all subexpressions
	and give an explicit generalized polynomial formula for the
	indicator of each cell.
	
	\begin{lemma}
		\label{lem:cubepart}
		Let $D\ge0$ and $m\ge1$ be integers, and let $p_1,\ldots,p_m$
		be generalized polynomial expressions on $\Z$ of formal degree at most $D$.
		Let $v_1,\ldots,v_B$ list the bracket components of $p_1,\ldots,p_m$.
		Fix an integer $M\ge 2^{D+1}$ and put
		\[
		C_{\mathbf t}=\left\{n\in\Z:
		\frac{t_b}{M}\le\{v_b(n)\}<\frac{t_b+1}{M}
		\text{ for }1\le b\le B\right\},
		\qquad \mathbf t\in\{0,\ldots,M-1\}^B.
		\]
		Then $\Z=\bigsqcup_{\mathbf t\in\{0,\ldots,M-1\}^B}C_{\mathbf t}$, and each $\ind_{C_{\mathbf t}}$
		is a generalized polynomial. For every expression $p$ occurring in the construction of
		$p_1,\ldots,p_m$ and every nonempty cell $C_{\mathbf t}$, we have
		\[
		\deg_{C_{\mathbf t}}p\le d(p).
		\]
	\end{lemma}
	
	\begin{proof}
		The intervals $[j/M,(j+1)/M)$, $0\le j<M$, partition $[0,1)$.
		Hence the sets $C_{\mathbf t}$ give the stated partition, and
		\[
		\ind_{C_{\mathbf t}}(n)
		=\prod_{b=1}^B
		\left(
		\left\lfloor v_b(n)-\frac{t_b}{M}\right\rfloor
		-\left\lfloor v_b(n)-\frac{t_b+1}{M}\right\rfloor
		\right)
		\]
		is a generalized polynomial. If $B=0$, the only cell is $\Z$.
		
		Fix a nonempty cell $C=C_{\mathbf t}$. We prove $\deg_C p\le d(p)$
		by induction on the expression for $p$. Constants have zero first
		differences, and $n\mapsto n$ has zero second differences.
		The sum and product cases follow from \cite[Lemma~3.6]{Tointon}.
		
		It remains to consider $p=\lfloor v_b\rfloor$. Let $d=d(v_b)$. Since $p=\lfloor v_b\rfloor$, the definition of
		formal degree gives $d(p)=d$. By induction, $\deg_C v_b\le d$.
		It remains to prove $\deg_C p\le d$.
		For $(n,\mathbf h)\in\mathcal Q_{d+1}(C)$, write
		$\nabla=\nabla_{h_{d+1}}\cdots\nabla_{h_1}$.
		By induction, $\nabla v_b(n)=0$. For every $\epsilon\in\cube{d+1}$, we have
		$n+\epsilon\cdot\mathbf h\in C_{\mathbf t}$, so
		$0\le\{v_b(n+\epsilon\cdot\mathbf h)\}-t_b/M<1/M$. Hence
		\[
		\begin{aligned}
			|\nabla p(n)|
			=\bigl|\nabla(\{v_b\}-t_b/M)(n)\bigr|
			&\le \sum_{\epsilon\in\cube{d+1}}
			\left(\{v_b(n+\epsilon\cdot\mathbf h)\}-\frac{t_b}{M}\right)\\
			&< \sum_{\epsilon\in\cube{d+1}}\frac1M
			= \frac{2^{d+1}}{M}\le 1.
		\end{aligned}
		\]
		Since $\nabla p(n)\in\Z$, we have $\nabla p(n)=0$ and hence
		$\deg_C p\le d(p)$.
	\end{proof}
	
	The following example shows that a function of local degree one on a
	cell need not agree there with any affine function.
	
	\begin{exam*}\label{ex:local-not-global}
		Let $p(n)=\lfloor\sqrt{2}\,n\rfloor$. Its formal degree is one, but
		$\nabla_1^2p(1)=p(3)-2p(2)+p(1)=4-4+1=1$.
		
		For $0\le j<4$, put
		$C_j=\{n\in\Z:j/4\le\{\sqrt{2}\,n\}<(j+1)/4\}$.
		Lemma~\ref{lem:cubepart} with $D=1$ and $M=4$ gives
		$\deg_{C_j}p\le1$. Thus, whenever $n,n+h,n+k,n+h+k\in C_j$,
		\[
		p(n+h+k)-p(n+k)=p(n+h)-p(n).
		\]
		For instance, $0,5,17,22\in C_0$, and the two increments of length
		$5$ agree: $p(22)-p(17)=31-24=7=p(5)-p(0)$.
		
		An affine function agreeing with $p$ at $0$ and $5$ must be
		$n\mapsto 7n/5$. Its value at $17$ is $119/5\ne24=p(17)$.
		Hence no affine function agrees with $p$ on $C_0$.
	\end{exam*}
	
	\subsection{Nilsystems and generalized polynomial weights}\label{sec:nilprelim}
	
	For a nonempty compact metric space $Y$, write $C(Y,\mathbb C)$ for the continuous functions on $Y$. Let $\mu$ be a Borel probability measure of $Y$. Denote
	$\operatorname{supp}\mu=\{y\in Y:\mu(U)>0\text{ for every open neighbourhood~}U \text{~of~} y\}$.
	Boundaries $\partial A=\overline A\setminus\operatorname{int}A$ are taken in $Y$.
	A homeomorphism $R:Y\to Y$ defines a \emph{topological dynamical system}
	$(Y,R)$.
	The system is \emph{uniquely ergodic} if it admits a unique
	$R$-invariant Borel probability measure.
	
	A $k$-step nilmanifold is a quotient $Y=\mathcal G/\Lambda$, where
	$\mathcal G$ is a nilpotent Lie group of class at most $k$ and
	$\Lambda$ is a discrete cocompact subgroup.  Write $m_Y$ for the normalized
	$\mathcal G$-invariant (Haar) measure. For $a\in\mathcal G$, the
	translation $R(g\Lambda)=ag\Lambda$ defines the nilsystem $(Y,m_Y,R)$,
	with the Borel $\sigma$-algebra understood \cite[Ch.~11]{HKbook}.
	We write $(Y,R)$ for the associated topological system.
	As in the introduction, a basic $k$-step nilsequence is
	$\xi(n)=\varphi(R^ny_0)$, $n\in\Z$, with $y_0\in Y$ and
	$\varphi\in C(Y,\mathbb C)$. A zero-step nilsequence is defined as a constant sequence. In averages over $\N$ we use $\xi|_\N$.
	
	\begin{lemma}[{\cite[Theorem~4.1(1),(2)]{BHK}}]\label{lem:nilequid}
		Let $(Y,R)$ be a nilsystem and $z\in Y$. The orbit closure
		$Z_z=\overline{\{R^nz:n\in\Z\}}$ has a unique $R$-invariant
		probability measure $m_z$. For every F\o lner sequence $\Phi$ in $\N$
		and every bounded Borel function $F:Z_z\to\mathbb C$ continuous
		$m_z$-almost everywhere,
		\[
		\lim_{N\to\infty}\Eav_{n\in\Phi_N}F(R^nz)=\int_{Z_z}F\,dm_z.
		\]
		If $R$ is ergodic for $m_Y$, then $Z_z=Y$ and $m_z=m_Y$ for every $z\in Y$.
	\end{lemma}
	Let $Y$ be a compact nilmanifold of dimension $d$.
	On each connected component $Y_0$, choose a coordinate map
	$\tau:Y_0\to[0,1)^d$ as in \cite[\S~0.18, \S1.5]{BL}.
	A function $J:Y\to\mathbb R$ is \emph{piecewise polynomial}
	if $J\circ\tau^{-1}$ is polynomial on each member of a finite
	partition of $[0,1)^d$ into sets defined by finitely many polynomial inequalities.
	Then $J$ is bounded and continuous $m_Y$-almost everywhere.
	For every $t\in\mathbb R$, $\ind_{J^{-1}(\{t\})}$ is also
	piecewise polynomial and $m_Y(\partial J^{-1}(\{t\}))=0$.

	\begin{lemma}[Bergelson--Leibman, {\cite[Theorem~A and Corollary~0.25]{BL}}]
		\label{lem:ppnil}
		Let $(Y,R)$ be a nilsystem, $y\in Y$, and $J:Y\to\mathbb R$ be
		piecewise polynomial. Then $n\mapsto J(R^ny)$ is a generalized
		polynomial on $\Z$. Conversely, every bounded generalized polynomial
		$W:\Z\to\mathbb R$ has a representation $W(n)=J(R^ny)$ for all
		$n\in\Z$, with $Y,R,y,J$ as above and $R$ ergodic for $m_Y$.
		Every bounded real generalized polynomial on $\Z$ has convergent
		averages along every F\o lner sequence in $\N$.
	\end{lemma}
	
	\subsection{Products of shifted weights}\label{sec:shiftedweights}
	
	We use the following two-index Cauchy condition for a family
	$(A_{N,k})_{N,k\ge1}$ in a normed space with
	$\sup_{N,k}\|A_{N,k}\|<\infty$. For every pair of sequences
	$N_j,M_j\to\infty$ and every increasing sequence $k_1<k_2<\cdots$, require
	\begin{equation}\label{eq:C}
		\left[d_j=\lim_{i\to\infty}\|A_{N_j,k_i}-A_{M_j,k_i}\|
		\ \text{exists for every } j\right]\quad\Longrightarrow\quad
		\lim_{j\to\infty}d_j=0 .
	\end{equation}

	\begin{lemma}\label{lem:base}
		Let $W:\Z\to\{0,1\}$ be a generalized polynomial, $m\ge0$ an integer,
		and $t_{s,k}\in\Z$ for $1\le s\le m$, $k\ge1$. Put
		$w_k(n)=\prod_{s=1}^m W(n+t_{s,k})$, with empty product $1$. Then 
		for every F\o lner sequence $\Phi$ in $\N$, 
		$A_{N,k}=\Eav_{n\in\Phi_N}w_k(n)$ satisfy \eqref{eq:C}.
	\end{lemma}
	\begin{proof}
		If $m=0$, $A_{N,k}=1$ for all $N,k$.
		Suppose $m\ge1$. By Lemma~\ref{lem:ppnil}, choose an ergodic nilsystem $(Y,m_Y,R)$,
		a point $y\in Y$, and a piecewise polynomial function $J$ such that
		$W(n)=J(R^ny)$ for all $n\in\Z$. Put $B=J^{-1}(\{1\})$.
		Then $\ind_B$ is piecewise polynomial, 
		$W(n)=\ind_B(R^ny)$ for any $n\in\Z$, and $ m_Y(\partial B)=0$.
		
		Fix $N_j,M_j\to\infty$ and $k_1<k_2<\cdots$ such that
		$d_j:=\lim_{i\to\infty}|A_{N_j,k_i}-A_{M_j,k_i}|$ exists for every $j$.
		By compactness of $Y^m$, pass to a further subsequence along which
		$R^{t_{s,k_i}}y\to z_s$ for every $1\le s\le m$. For all $n\in\Z$, put
		$b(n)=\prod_{s=1}^m \ind_B(R^nz_s)$ and 
		$b_L=\Eav_{n\in\Phi_L}b(n)$.
		By Lemma~\ref{lem:ppnil}, each $n\mapsto \ind_B(R^nz_s)$ is a
		generalized polynomial. Their product $b$ is a $\{0,1\}$-valued generalized polynomial.
		By Lemma~\ref{lem:ppnil}, bounded generalized polynomials have
		convergent F\o lner averages. Hence
		$b_L=\Eav_{n\in\Phi_L}b(n)$ converges as $L\to\infty$.
		
		Let $E=\bigcup_{s=1}^m\{n\in\N:R^nz_s\in\partial B\}$ and
		$e_L=|E\cap\Phi_L|/|\Phi_L|$. Since $\partial B$ is closed and
		$m_Y(\partial B)=0$, Lemma~\ref{lem:nilequid} gives
		\[
		e_L\le\sum_{s=1}^m\Eav_{n\in\Phi_L}\ind_{\partial B}(R^nz_s)
		\longrightarrow m\,m_Y(\partial B)=0.
		\]
		For any $n\in\N\setminus E$ and  $1\le s\le m$,  $\ind_B$ is continuous
		at $R^nz_s$. Then for all
		sufficiently large $i$, we have $\ind_B(R^{n+t_{s,k_i}}y)=\ind_B(R^nz_s)$. For fixed $L$, since the set $\Phi_L\setminus E$
		is finite, $w_{k_i}=b$ on $\Phi_L\setminus E$ for all sufficiently large $i$.
		On $\Phi_L\cap E$ we have $|w_{k_i}-b|\le1$. Consequently,
		\[
		\limsup_{i\to\infty}|A_{L,k_i}-b_L|\le e_L.
		\]
		Taking $L=N_j$ and $L=M_j$, by the triangle inequality, we have
		\[
		d_j\le e_{N_j}+|b_{N_j}-b_{M_j}|+e_{M_j}\longrightarrow0\quad
		\text{as~}j\to\infty.
		\]
		This proves \eqref{eq:C}.
	\end{proof}
	
	\section{Norm and scalar estimates for operator averages}\label{sec:descent}
	In this section, we establish a Cauchy criterion for $L^2$ convergence of operator averages
	and recall a van der Corput inequality for the uniformity seminorm bounds.

	\subsection{A Cauchy criterion for operator averages}
	Write $P^*$ for the Hilbert space adjoint of $P$ on $L^2(\mu)$.
	In the induction of Section~\ref{sec:filtered}, a Walsh reduction
	replaces an operator average by averages of $P_{n,k}P_{n+h_k,k}^*$.
	The shift $h_k$ can depend on the column $k$. The following lemma
	recovers the two-index Cauchy condition \eqref{eq:C} for the original
	averages from that condition for every choice of shifts in the reduced
	ones. Compare \cite[\S3]{Walsh} and \cite[Propositions~9 and~11]{Tao}.
	
	\begin{lemma}\label{lem:walsh}
		Let $(X,\mathcal X,\mu)$ be a probability space and $\Phi=(\Phi_N)$ a F\o lner sequence in $\N$.
		For $n\in\Z$ and $k\ge1$, let
		$P_{n,k}:L^2(\mu)\to L^2(\mu)$ be complex-linear
		operators satisfying
		\[
		\begin{aligned}
			\|P_{n,k}u\|_2
			&\le\|u\|_2
			&& (u\in L^2(\mu)),\\
			\|P_{n,k}u\|_\infty,\ \|P_{n,k}^*u\|_\infty
			&\le\|u\|_\infty
			&& (u\in L^\infty(\mu)).
		\end{aligned}
		\]
		Put $A_{N,k}=\Eav_{n\in\Phi_N}P_{n,k}$.
		Suppose that for every sequence $h_k\in\Z$ and
		every sequence $v_k\in L^\infty(\mu)$ with
		$\|v_k\|_\infty\le1$,
		$\left(
		\Eav_{n\in\Phi_N}P_{n,k}P_{n+h_k,k}^*v_k
		\right)_{N,k\ge1}$
		satisfies \eqref{eq:C} in $L^2(\mu)$.
		Then, for every sequence $f_k\in L^\infty(\mu)$
		with $\|f_k\|_\infty\le1$,
		$(A_{N,k}f_k)_{N,k\ge1}$ also satisfies
		\eqref{eq:C} in $L^2(\mu)$.
	\end{lemma}
	
	\begin{proof}
		Suppose the conclusion fails for a sequence $(f_k)$ with
		$\|f_k\|_\infty\le1$. By \eqref{eq:C}, there are $N_j,M_j\to\infty$
		and $k_i\uparrow\infty$ for which
		$d_j:=\lim_{i\to\infty}\|(A_{N_j,k_i}-A_{M_j,k_i})f_{k_i}\|_2$
		exists for every $j$, but $d_j\not\to0$ as $j\to\infty$.
		Choose $\rho>0$ and pass to a subsequence in $j$ such that
		$d_j\ge\rho$ for every $j$.
		Put $D_{j,k}=A_{N_j,k}-A_{M_j,k}$. With
		$g_i=f_{k_i}$ we have
		\[
		\liminf_{j\to\infty}\liminf_{i\to\infty}
		\|D_{j,k_i}g_i\|_2\ge\rho. \tag{*}
		\]
		We shall modify $g_i$ to decrease $\|g_i\|_2^2$
		while keeping $(*)$ valid.
		
		We first show that for any $k_i\uparrow\infty$,
		$L_i\to\infty$, and uniformly $L^\infty$-bounded
		$v_i$, some subsequence satisfies
		\[
		\lim_{j\to\infty}\limsup_{i\to\infty}
		\|D_{j,k_i}A_{L_i,k_i}^*v_i\|_2=0. \tag{**}
		\]
		Without loss of generality, assume $\|v_i\|_\infty\le1$.
		Put $S_i=\Phi_{L_i}$ and
		$R_{N,i}(h)=\Eav_{n\in\Phi_N}
		P_{n,k_i}P_{n+h,k_i}^*v_i$.
		Writing $m=n+h$ in the adjoint average gives
		\[
		\begin{aligned}
			\left\|A_{N,k_i}A_{L_i,k_i}^*v_i
			-\Eav_{h\in S_i}R_{N,i}(h)\right\|_2
			&=
			\left\|\Eav_{n\in\Phi_N}\frac1{|S_i|}
			\left(\sum_{h\in S_i-n}-\sum_{h\in S_i}\right)
			P_{n,k_i}P_{n+h,k_i}^*v_i\right\|_2\\
			&\le\Eav_{n\in\Phi_N}
			\frac{|(S_i-n)\triangle S_i|}{|S_i|}
			\xrightarrow[i\to\infty]{}0.
		\end{aligned}
		\]
		for every fixed $N$, by the F\o lner property.
		
		For $h\in S_i$, define
		\[
		x_{i,h}=
		\bigl(\|R_{N_j,i}(h)-R_{M_j,i}(h)\|_2\bigr)_{j\ge1}
		\in K:=[0,2]^\N.
		\]
		Since $K$ is compact metrizable in the product topology, pass to a subsequence such that
		$\sigma_i=|S_i|^{-1}\sum_{h\in S_i}\delta_{x_{i,h}}$
		converges in the weak-$*$ topology to some Borel probability measure $\sigma$ on $K$.
		
		Fix $x=(x_j)_{j\ge1}\in\operatorname{supp}\sigma$.
		For every $d\ge1$ the neighborhood
		$B_d=\{z\in K:|z_j-x_j|<1/d,\ 1\le j\le d\}$ has positive
		$\sigma$-measure. Weak-$*$ convergence gives
		$\liminf_i\sigma_i(B_d)\ge\sigma(B_d)>0$. We can therefore choose
		increasing $i_s$ and $h_s\in S_{i_s}$ with $x_{i_s,h_s}\in B_s$.
		For each fixed $j$ this gives
		\[
		x_j=\lim_{s\to\infty}
		\|R_{N_j,i_s}(h_s)-R_{M_j,i_s}(h_s)\|_2 .
		\]
		
		For each $s$, set $h_{k_{i_s}}=h_s$ and
		$w_{k_{i_s}}=v_{i_s}$, and set $h_k=w_k=0$
		at all remaining indices. Applying \eqref{eq:C}
		along $(k_{i_s})$ gives $x_j\to0$ as $j\to\infty$.
		Since $x$ was arbitrary, this holds on
		$\operatorname{supp}\sigma$.
		
		For each fixed $j$, by the preceding F\o lner estimate
		and the triangle inequality, we have
		\[
		\begin{aligned}
			\limsup_{i\to\infty}
			\|D_{j,k_i}A_{L_i,k_i}^*v_i\|_2
			&\le\lim_{i\to\infty}\Eav_{h\in S_i}
			\|R_{N_j,i}(h)-R_{M_j,i}(h)\|_2\\
			&=\lim_{i\to\infty}\int_K x_j\,d\sigma_i(x)
			=\int_K x_j\,d\sigma(x).
		\end{aligned}
		\]
		Since $0\le x_j\le2$ and $x_j\to0$
		$\sigma$-almost everywhere, by the dominated convergence theorem,
		$\lim_{j\to\infty}\int_Kx_j\,d\sigma(x)=0$.
		This proves $(**)$.
		
		We now return to $(*)$. For any sufficiently large
		$s$, choose $i_s$ strictly increasing with
		$\|D_{s,k_{i_s}}g_{i_s}\|_2\ge\rho/2$.
		Put $l_s=k_{i_s}$, $f_s=g_{i_s}$, and
		\[
		u_s=f_s-\frac14D_{s,l_s}^*D_{s,l_s}f_s.
		\]
		Since $D_{s,l_s}^*
		=A_{N_s,l_s}^*-A_{M_s,l_s}^*$ and
		$D_{s,l_s}f_s$ is uniformly bounded in
		$L^\infty$, apply $(**)$ first with $L_s=N_s$
		and then with $L_s=M_s$.
		Passing to a common subsequence gives
		\[
		\lim_{j\to\infty}\limsup_{s\to\infty}
		\|D_{j,l_s}D_{s,l_s}^*D_{s,l_s}f_s\|_2=0.
		\]
		For every fixed $j$, the triangle inequality yields
		\[
		\begin{aligned}
			\liminf_{s\to\infty}\|D_{j,l_s}u_s\|_2
			\ge\liminf_{i\to\infty}
			\|D_{j,k_i}g_i\|_2
			-\frac14\limsup_{s\to\infty}
			\|D_{j,l_s}D_{s,l_s}^*D_{s,l_s}f_s\|_2.
		\end{aligned}
		\]
		Taking $\liminf_{j\to\infty}$ and using $(*)$,
		we obtain
		\[
		\liminf_{j\to\infty}\liminf_{s\to\infty}
		\|D_{j,l_s}u_s\|_2\ge\rho.
		\]
		Moreover,
		$\sup_s\|u_s\|_\infty
		\le2\sup_i\|g_i\|_\infty<\infty$, and $u_s$ also satisfies $(*)$ with indices $(l_s)$.
		
		Since $\|D_{s,l_s}^*g\|_2\le2\|g\|_2$
		for every $g\in L^2(\mu)$, we have
		\[
		\begin{aligned}
			\|u_s\|_2^2
			&=\|f_s\|_2^2
			-\frac12\|D_{s,l_s}f_s\|_2^2
			+\frac1{16}\|D_{s,l_s}^*D_{s,l_s}f_s\|_2^2\\
			&\le\|f_s\|_2^2
			-\frac14\|D_{s,l_s}f_s\|_2^2\\
			&\le\|f_s\|_2^2-\frac{\rho^2}{16}.
		\end{aligned}
		\]
		Let
		\[
		\mathcal E=\left\{
		\sup_i\|f_i\|_2^2:
		\begin{array}{l}
			k_i\uparrow\infty,\quad
			\sup_i\|f_i\|_\infty<\infty,\\
			\displaystyle
			\liminf_{j\to\infty}\liminf_{i\to\infty}
			\|D_{j,k_i}f_i\|_2\ge\rho
		\end{array}
		\right\}.
		\]
		The preceding construction shows that for every
		$e\in\mathcal E$, there exists $e'\in\mathcal E$ with
		$e'\le e-\rho^2/16$.
		By $(*)$ and $\mu(X)=1$, we have
		$e_0:=\sup_i\|g_i\|_2^2\in\mathcal E$
		and $e_0\le1$. 
		Hence, by induction, for every $r\ge1$
		there exists $e_r\in\mathcal E$ such that
		\[
		0\le e_r\le e_0-\frac{r\rho^2}{16}
		\le1-\frac{r\rho^2}{16}.
		\]
		Taking an integer $r>16/\rho^2$
		gives a contradiction.
	\end{proof}

	\subsection{Local uniformity seminorms}
	Let $\Phi=(\Phi_N)$ be a F\o lner sequence in $\N$ and
	$\mathcal B$ a countable family of bounded sequences on $\Z$.
	Write $\mathcal C z=\overline z$.
	Following \cite[\S3.1]{FH}, we say that $\mathcal B$
	\emph{admits joint correlations} along $\Phi$ if
	\[
	\lim_{N\to\infty}\Eav_{n\in\Phi_N}
	\prod_{i=1}^m \mathcal C^{\eta_i}b_i(n+t_i)
	\]
	exists for all $m\ge1$, $b_i\in\mathcal B$, $t_i\in\Z$ and
	$\eta_i\in\{0,1\}$. For $\mathcal B=\{v\}$, we say that
	$v$ \emph{admits correlations} along $\Phi$.
	
	By diagonal extraction, every countable family admits joint
	correlations along a subsequence of any given F\o lner sequence.
	This property is preserved under finite sums, products,
	conjugation and integer shifts.
	
	For a bounded sequence $v$ admitting correlations along $\Phi$
	and $q\in\N$, define
	\[
	\|v\|_{\Phi,q}^{2^q}
	=
	\lim_{H\to\infty}\Eav_{\mathbf h\in[H]^q}
	\lim_{N\to\infty}\Eav_{n\in\Phi_N}
	\prod_{\epsilon\in\cube{q}}
	\mathcal C^{|\epsilon|}v(n+\epsilon\cdot\mathbf h).
	\]
	The outer limit exists by Lemma~\ref{lem:localseminorms}.
	Set
	\[
	\|v\|_{U^q(\N)}=\sup_\Phi\|v\|_{\Phi,q},
	\]
	where $\Phi$ ranges over all F\o lner sequences in $\N$
	along which $v$ admits correlations.
	
	For sequences defined on $\N$, we use the zero extension to $\Z$.
	Different bounded extensions give the same limits, since each
	correlation is affected at only finitely many positive indices.
	\begin{lemma}[Uniformity seminorms, {\cite[\S3.1 and Appendix~A.1]{FH}}]
		\label{lem:localseminorms}
		Let $v,v':\Z\to\mathbb C$ be bounded sequences
		such that the family $\{v,v'\}$ admits joint correlations along
		a F\o lner sequence $\Phi$.
		Then $\|v\|_{\Phi,q}$ exists for every $q\ge1$,
		and for every $c\in\mathbb C$,
		\[
		\begin{gathered}
			0\le\|v\|_{\Phi,q}\le\|v\|_\infty,\qquad
			\left|\lim_{N\to\infty}\Eav_{n\in\Phi_N}v(n)\right|
			\le\|v\|_{\Phi,1},\\
			\|v+v'\|_{\Phi,q}\le\|v\|_{\Phi,q}+\|v'\|_{\Phi,q},
			\quad
			\|cv\|_{\Phi,q}=|c|\|v\|_{\Phi,q},
			\quad
			\|\overline{v}\|_{\Phi,q}=\|v\|_{\Phi,q}.
		\end{gathered}
		\]
		For $h\in\Z$, put $\Delta_hv(n)=v(n)\overline{v(n+h)}$.
		Then
		\[
		\|v\|_{\Phi,q+1}^{2^{q+1}}
		=\lim_{H\to\infty}\Eav_{h\in[H]}
		\|\Delta_hv\|_{\Phi,q}^{2^q}.
		\]
		Moreover, $\|v\|_{\Phi',q}=\|v\|_{\Phi,q}$
		for every subsequence $\Phi'$ of $\Phi$.
	\end{lemma}
	
	%
	
	We need the following version of the van der Corput Lemma; see Edeko--Kreidler--Nagel, {\cite[Corollary~6.6]{EKN}}, also \cite[Chapter 21]{HKbook}.
	
	\begin{lemma}
		\label{lem:scalar-adjoint}
		Let $\Phi$ be a F\o lner sequence in $\N$,  $\mathcal H$  a complex
		Hilbert space and  $(y_n)_{n\in\Z}$ a bounded sequence in $\mathcal H$.
		Then
		\[
		\limsup_{N\to\infty}\left\|\Eav_{n\in\Phi_N}y_n\right\|^2
		\le \liminf_{H\to\infty}\Eav_{h\in[H]}\limsup_{N\to\infty}
		\operatorname{Re}\Eav_{n\in\Phi_N}\langle y_{n+h},y_n\rangle .
		\]
	\end{lemma}
	
	\section{Local Walsh reductions and norm convergence}\label{sec:filtered}
	
	In this section, we adapt Walsh's finite-complexity induction to maps defined on
	subsets of $\Z$. We first bound the number of reductions
	independently of the shifts, and then apply
	Lemma~\ref{lem:walsh} to prove Theorem~\ref{thm:main}.
	
	\subsection{Local Walsh reductions}
	
	Let $\Gamma$ be a group. For $E\subseteq\Z$ and $h\in\Z$, put
	\[
	E(h)=E\cap(E-h)=\{n\in E:n+h\in E\}.
	\]
	We use the same notation for indexed sets, so
	$E_k^{(t)}(h)=E_k^{(t)}\cap(E_k^{(t)}-h)$.
	For $b:E\to\Gamma$, define $D_hb:E(h)\to\Gamma$ by
	\[
	D_hb(n)=b(n)^{-1}b(n+h).
	\]
	
	Walsh's induction uses degree bounds for products, commutators
	and discrete differences \cite[Lemma~4.1]{Walsh}; see also
	\cite{ZK2016} for a formulation using filtrations.
	Here each difference restricts the domain from $E$ to $E(h)$.
	We now state the degree conditions for maps defined on subsets of $\Z$.
	
	\begin{defn}
		Let $L\ge0$ be an integer. For $E\subseteq\Z$, let
		$\Gamma^E$ denote the group of maps $b:E\to\Gamma$, with
		pointwise multiplication
		$(bc)(n)=b(n)c(n)$ for any $n\in E$.
		A \emph{local degree filtration of length $L$} is a family
		of subgroups $\mathcal F_j(E)\le\Gamma^E$, indexed by
		$E\subseteq\Z$ and $j=0,\ldots,L$, such that
		\[
		\mathcal F_0(E)\subseteq\cdots\subseteq\mathcal F_L(E),
		\]
		and the following conditions hold.
		\begin{enumerate}
			\item[(F1)] If $A\subseteq E$ and $b\in\mathcal F_r(E)$ for
			some $0\le r\le L$, then $b|_A\in\mathcal F_r(A)$.
			
			\item[(F2)] Every map in $\mathcal F_0(E)$ is constant on $E$.
			
			\item[(F3)] If $b\in\mathcal F_r(E)$ for some $1\le r\le L$,
			then $D_hb\in\mathcal F_{r-1}(E(h))$ for every $h\in\Z$.
		\end{enumerate}
	\end{defn}
	Let $p,q:E\to\Gamma$ occupy distinct positions in an ordered family.
	If $p^{-1}q\in\mathcal F_0(E)$, a \emph{level-zero merge} of $q$ into $p$
	deletes the position of $q$ and retains that of $p$. The remaining maps stay in the same order and are still defined on $E$.
	
	We use Walsh's bracket \cite[\S3, pp.~1672--1673]{Walsh}. For
	$p,q:E\to\Gamma$, set
	$\langle p\mid q\rangle_h(n)=p(n)p(n+h)^{-1}q(n+h)$ for $n\in E(h)$.
	Let $\mathbf p=(p^{(j)})_{j\in I}$ be a finite ordered family of maps
	$E\to\Gamma$. For $i\in I$ and $h\in\Z$, define the reduction at
	position $i$ with shift $h$ by
	\begin{equation*}
		\mathcal R_h^{(i)}(\mathbf p)
		=\Bigl((p^{(j)}|_{E(h)})_{j\in I\setminus\{i\}},\quad
		(\langle p^{(i)}\mid p^{(j)}\rangle_h)_{j\in I\setminus\{i\}}\Bigr).
	\end{equation*}
	The two entries for $j$ have indices $(j,0)$ and $(j,1)$,
	respectively. We count positions even when the corresponding maps agree.
	By the definition of $D_h$, for $j\ne i$,
	\[
	(p^{(j)}|_{E(h)})^{-1}\langle p^{(i)}\mid p^{(j)}\rangle_h
	=D_h\bigl((p^{(i)})^{-1}p^{(j)}\bigr).
	\]
	
	\begin{exam}[Walsh reduction at position $2$]\label{ex:walsh-reduction}
		Take $\Gamma=(\Z,+)$ and $E=\Z$. For each $A\subseteq\Z$, use the
		filtration of length $1$ given by
		\[
		\begin{aligned}
			\mathcal F_0(A)
			&=\{p:A\to\Z \mid \exists\,c\in\Z,\ \forall n\in A,\ p(n)=c\},\\
			\mathcal F_1(A)
			&=\{p:A\to\Z \mid \exists\,a,c\in\Z,\ \forall n\in A,\ p(n)=an+c\}.
		\end{aligned}
		\] Let $\mathbf p=(p^{(1)},p^{(2)},p^{(3)})$, where
		$p^{(1)}(n)=n$, $p^{(2)}(n)=2n$, and $p^{(3)}(n)=0$.
		Fix $h\in\Z$. Since $E(h)=\Z$, reducing at position $2$ gives
		\[
		\mathcal R_h^{(2)}(\mathbf p)
		=\bigl(p^{(1)},p^{(3)},
		\langle p^{(2)}\mid p^{(1)}\rangle_h,
		\langle p^{(2)}\mid p^{(3)}\rangle_h\bigr).
		\]
		By the definition of the Walsh bracket, for every $n\in\Z$,
		\[
		\begin{aligned}
			\langle p^{(2)}\mid p^{(1)}\rangle_h(n)
			&=2n-2(n+h)+(n+h)=n-h,\\
			\langle p^{(2)}\mid p^{(3)}\rangle_h(n)
			&=2n-2(n+h)+0=-2h.
		\end{aligned}
		\]
		Thus $\mathcal R_h^{(2)}(\mathbf p)(n)=(n,0,n-h,-2h)$.
	\end{exam}
	
	\begin{exam}[Level-zero merge]\label{ex:level-zero-merge}
		Use the same group, domain, and filtration as in Example~\ref{ex:walsh-reduction}.
		Let $\mathbf q=(q^{(1)},q^{(2)},q^{(3)})$, where
		$q^{(1)}(n)=n$, $q^{(2)}(n)=0$, and $q^{(3)}(n)=n-3$.
		In this filtration $\mathcal F_0(\Z)$ consists of the constant
		integer-valued maps. Since
		\[
		q^{(3)}(n)-q^{(1)}(n)=-3 \qquad(n\in\Z),
		\]
		we have $q^{(3)}-q^{(1)}\in\mathcal F_0(\Z)$. We may therefore
		merge position $3$ into position $1$. The resulting ordered family
		is $(q^{(1)},q^{(2)})$ on $\Z$.
	\end{exam}
	\begin{lemma}\label{lem:walsh-reductions}
		Let $\Gamma$ be a group and let $L\ge0$ be an integer. Let $\mathcal F$ be a local degree filtration of length $L$ on $\Gamma$.
		Fix integers $0\le r\le L$ and $b\ge1$. Suppose $S\subseteq\Z$ and
		$p^{(1)},\ldots,p^{(b)}:S\to\Gamma$ satisfy
		$(p^{(b)})^{-1}p^{(j)}\in\mathcal F_r(S)$ for $1\le j\le b$.
		One can prescribe reorderings, level-zero merges, and exactly
		$\eta=\eta_r(b)$ Walsh reductions that leave only $p^{(b)}|_{E^{(\eta)}}$.
		The operations and all choices of positions depend only on $r,b$.
		They work for every $h_1,\ldots,h_\eta\in\Z$, with $E^{(0)}=S$ and
		$E^{(t)}=E^{(t-1)}(h_t)$ for $1\le t\le\eta$.
		The position obtained from $b$ by taking
		the restriction at each reduction is never selected for reduction
		or deleted in a merge.
	\end{lemma}
	
	\begin{proof}
		Let $P(r,m)$ denote the assertion applied to $m$ maps
		$p^{(1)},\ldots,p^{(m)}$ satisfying
		$(p^{(m)})^{-1}p^{(i)}\in\mathcal F_r(S)$ for all $1\le i\le m$, and let
		$A(r)$ mean that $P(r,m)$ holds for every $m\ge1$.
		We prove $A(r)$ by induction on $r$.
		
		If $r=0$, then $(p^{(m)})^{-1}p^{(i)}\in\mathcal F_0(S)$
		for every $i<m$. One can merge each of the first $m-1$ maps into $p^{(m)}$. Thus $\eta_0(m)=0$, proving $A(0)$.
		
		Fix $1\le r\le L$ and assume $A(r-1)$. We prove $P(r,m)$ by induction
		on $m$. For $m=1$, take $\eta_r(1)=0$. Suppose $m\ge2$ and assume
		$P(r,m-1)$. Since $\mathcal F_r(S)$ is a group, for $i<m$ we have
		\[
		(p^{(m-1)})^{-1}p^{(i)}
		=\bigl((p^{(m)})^{-1}p^{(m-1)}\bigr)^{-1}
		\bigl((p^{(m)})^{-1}p^{(i)}\bigr)
		\in\mathcal F_r(S).
		\]
		Apply $P(r,m-1)$ to the first $m-1$ maps. Perform these reductions on $(p^{(1)},\ldots,p^{(m)})$,
		selecting and merging only positions obtained from
		$p^{(1)},\ldots,p^{(m-1)}$. After $u=\eta_r(m-1)$ reductions and the
		prescribed merges, only $p=p^{(m-1)}|_{E^{(u)}}$ remains from those
		maps. At every reduction each position obtained from $p^{(m)}$ gives
		two positions, so the family can now be written as
		$(p,q_1,\ldots,q_{2^u})$. Select $p$ for one more reduction. By the
		definition of the reduction, the maps at the remaining $2^{u+1}$ positions are
		\[
		q_j|_{E^{(u+1)}}\quad\text{and}\quad
		\langle p\mid q_j\rangle_{h_{u+1}}
		\qquad(1\le j\le 2^u).
		\]
		
		To apply $P(r-1,2^{u+1})$, for each $E\subseteq S$ put
		$\mathcal K_j(E)=(p^{(j)}|_E)\mathcal F_{r-1}(E)$ for all $ 1\le j\le m$.
		By restriction (F1), $((p^{(m)})^{-1}p^{(j)})|_E\in\mathcal F_r(E)$.
		Since $\mathcal F_{r-1}(E)\subseteq\mathcal F_r(E)$, we have
		\[
		\bigcup_{j=1}^m \mathcal K_j(E)\subseteq (p^{(m)}|_E)\mathcal F_r(E).
		\]
		If the selected map $v$ and another map $q$ belong to this union,
		write $v=(p^{(m)}|_E)c$ and $q=(p^{(m)}|_E)c'$ with
		$c,c'\in\mathcal F_r(E)$. Then $v^{-1}q=c^{-1}c'\in\mathcal F_r(E)$.
		The difference assumption gives $D_h(v^{-1}q)\in\mathcal F_{r-1}(E(h))$.
		If $q\in \mathcal K_j(E)$, then $q|_{E(h)}\in \mathcal K_j(E(h))$ by restriction, and hence
		\[
		\bigl\{q|_{E(h)},\,\langle v\mid q\rangle_h\bigr\}\subseteq \mathcal K_j(E(h)),
		\qquad
		\langle v\mid q\rangle_h=(q|_{E(h)})D_h(v^{-1}q).
		\]
		Each $p^{(j)}$ starts in $\mathcal K_j(S)$. Thus the inclusion holds at every stage, since merges only remove positions. In particular, $q_1,\ldots,q_{2^u}$ lie in $\mathcal K_m(E^{(u)})$.
		After the reduction at $p$, all $2^{u+1}$ remaining maps lie in
		$\mathcal K_m(E^{(u+1)})
		=(p^{(m)}|_{E^{(u+1)}})\mathcal F_{r-1}(E^{(u+1)})$.
		
		One of the $q_j$ is $p^{(m)}|_{E^{(u)}}$, obtained by restriction
		at each of the first $u$ reductions and denote $q_{j^*}:=p^{(m)}|_{E^{(u)}}$. Reducing $(p,q_1,\ldots,q_{2^u})$ at its first position gives,
		in particular, the restriction
		$q_{j^*}|_{E^{(u+1)}}=p^{(m)}|_{E^{(u+1)}}$. Move this position to the
		end and apply $P(r-1,2^{u+1})$. By the induction hypothesis, this position is kept at every step.
		The final family is
		$(p^{(m)}\big|_{E^{(\eta_r(m))}})$.	
		The first stage uses $u=\eta_r(m-1)$ reductions. The reduction at
		$p=p^{(m-1)}|_{E^{(u)}}$ uses one more, and the last stage uses
		$\eta_{r-1}(2^{u+1})$. Hence the total is
		$\eta_r(m)=u+1+\eta_{r-1}(2^{u+1})$
		and the sole remaining map is $p^{(m)}|_{E^{(\eta_r(m))}}$.
		The induction hypotheses prescribe the operations in the first and
		last stages. Between them, we select the sole remaining position
		from the first $m-1$ maps and move the position obtained by taking
		only restrictions to the end. Thus all choices depend only on $r,m$.
		This proves $P(r,m)$.
		Induction on $m$ now gives $A(r)$ from $A(r-1)$. Since $A(0)$
		holds, induction on $r$ proves the lemma.
	\end{proof}
	
	\begin{lemma}
		\label{lem:walsh-adjoint-product}
		Let $(X,\mathcal X,\mu)$ be a probability space and let $T=(T_g)_{g\in \Gamma}$ be a measure-preserving action of a group $\Gamma$ on $X$. Let $E\subseteq\Z$, let $I$ be a
		finite ordered set containing $0$, and let $\mathbf v=(v^{(j)})_{j\in I}$
		be a family of maps $E\to\Gamma$ with $v^{(0)}(n)=1_\Gamma$ for every $n\in E$.
		Fix $i\in I\setminus\{0\}$ and $h\in\Z$, and perform one
		Walsh reduction at position $i$ with shift $h$. On $E(h)=\{n\in E:n+h\in E\}$,
		the two maps for each $j\in I\setminus\{i\}$ in the reduced family
		$\mathbf q=\mathcal R_h^{(i)}(\mathbf v)$ are
		$q^{(j,0)}(n)=v^{(j)}(n)$ and $
		q^{(j,1)}(n)=v^{(i)}(n)v^{(i)}(n+h)^{-1}v^{(j)}(n+h)$.
		
		Let $f_j\in L^\infty(\mu)$ with $\|f_j\|_\infty\le1$ for $j\in I$.
		Let $w:\Z\to\mathbb C$ be supported on $E$ with $|w|\le1$. For $n\in E$, let $B_n=w(n)\prod_{j\in I\setminus\{i\}}U_{v^{(j)}(n)}f_j$ and  define
		$P_n:L^2(\mu)\to L^2(\mu)$ by
		$P_nz=B_n\,U_{v^{(i)}(n)}z$.
		Set $P_n=0$ for $n\notin E$ and let $P_n^*$ denote its $L^2$-adjoint. Given $u\in L^\infty(\mu)$ with $\|u\|_\infty\le1$,
		put $g_0=u\overline{f_0}$ and $g_j=\overline{f_j}$ for
		$j\in I\setminus\{0,i\}$. Then
		\begin{equation}\label{eq:filtered-adjoint-product}
			P_nP_{n+h}^*u
			=\Delta_hw(n)\prod_{j\in I\setminus\{i\}}
			\bigl(U_{q^{(j,0)}(n)}f_j\bigr)
			\bigl(U_{q^{(j,1)}(n)}g_j\bigr)
			\qquad(n\in E(h)).
		\end{equation}
		For $n\notin E(h)$, $P_nP_{n+h}^*u=0$.
	\end{lemma}
	
	\begin{proof}
		For $n\in E$, we have $\|B_n\|_\infty\le1$, and
		unitarity gives
		$P_n^*z=U_{v^{(i)}(n)^{-1}}(\overline{B_n}z)$.
		For $n\in E(h)$, since $v^{(0)}(n+h)=1_\Gamma$, we have
		\[
		\begin{aligned}
			\overline{B_{n+h}}u
			=\overline{w(n+h)}\,u\overline{f_0}
			\prod_{j\in I\setminus\{0,i\}}
			U_{v^{(j)}(n+h)}\overline{f_j}
			=\overline{w(n+h)}
			\prod_{j\in I\setminus\{i\}}
			U_{v^{(j)}(n+h)}g_j.
		\end{aligned}
		\]
		Then
		\[
		\begin{aligned}
			P_nP_{n+h}^*u
			&=B_nU_{v^{(i)}(n)}
			U_{v^{(i)}(n+h)^{-1}}(\overline{B_{n+h}}u)\\
			&=B_nU_{v^{(i)}(n)v^{(i)}(n+h)^{-1}}
			(\overline{B_{n+h}}u)\\
			&=\Delta_hw(n)
			\prod_{j\in I\setminus\{i\}}
			\bigl(U_{v^{(j)}(n)}f_j\bigr)
			\bigl(U_{v^{(i)}(n)v^{(i)}(n+h)^{-1}v^{(j)}(n+h)}g_j\bigr)\\
			&=\Delta_hw(n)
			\prod_{j\in I\setminus\{i\}}
			\bigl(U_{q^{(j,0)}(n)}f_j\bigr)
			\bigl(U_{q^{(j,1)}(n)}g_j\bigr).
		\end{aligned}
		\]
		If $n\notin E(h)$, then $n\notin E$ or $n+h\notin E$,
		so $P_nP_{n+h}^*u=0$.
		This proves the lemma.
	\end{proof}
	
	\begin{lemma}\label{lem:filtered-arrays}
		Let $\ell,L\ge1$. Let $(X,\mathcal X,\mu)$ be a probability space and let $T=(T_g)_{g\in \Gamma}$ be a measure-preserving action of a group $\Gamma$ on $X$. Let $\Phi=(\Phi_N)$ be a F\o lner sequence in $\N$.
		Let $\mathcal F$ be a local degree filtration of length $L$ on $\Gamma$.
		Set $\eta=\eta_L(\ell+1)$ as in Lemma~\ref{lem:walsh-reductions}.
		\begin{enumerate}

			\item[(i)] Let $S\subseteq\Z$, $p^{(0)}=1_\Gamma$, and
			$p^{(j)}\in\mathcal F_L(S)$ for $1\le j\le\ell$. Let
			$f_j\in L^\infty(\mu)$ with $\|f_j\|_\infty\le1$ for $0\le j\le\ell$.
			Suppose $v:\Z\to\mathbb C$ admits correlations along $\Phi$,
			$|v(n)|\le1$ for all $n$, and $v=0$ outside $S$. Then
			\[
			\limsup_{N\to\infty}\left|\frac1{|\Phi_N|}
			\sum_{n\in\Phi_N\cap S}v(n)
			\int_X\prod_{j=0}^{\ell}U_{p^{(j)}(n)}f_j\,d\mu\right|
			\le\|v\|_{\Phi,\eta+1}.
			\]
			\item[(ii)] Fix a generalized polynomial $W:\Z\to\{0,1\}$ and
			an integer $m\ge0$. For each $k\ge1$, let $S_k\subseteq\Z$,
			$p_k^{(0)}=1_\Gamma$, and $p_k^{(j)}\in\mathcal F_L(S_k)$
			for $1\le j\le\ell$. Choose integers $t_{1,k},\ldots,t_{m,k}$
			so that $w_k(n)=\prod_{b=1}^m W(n+t_{b,k})$ vanishes outside
			$S_k$, with empty product equal to one.
			For $f_{j,k}\in L^\infty(\mu)$ with $\|f_{j,k}\|_\infty\le1$
			$(0\le j\le\ell)$, put
			\[
			A_{N,k}=\frac1{|\Phi_N|}\sum_{n\in\Phi_N\cap S_k}w_k(n)
			\prod_{j=0}^{\ell}U_{p_k^{(j)}(n)}f_{j,k}.
			\]
			Then $(A_{N,k})_{N,k\ge1}$ satisfies the two-index Cauchy
			condition \eqref{eq:C} in $L^2(\mu)$.
		\end{enumerate}
	\end{lemma}
	
	\begin{proof}
		
		Apply Lemma~\ref{lem:walsh-reductions} at level $L$ to
		$(p^{(1)},\ldots,p^{(\ell)},p^{(0)})$ in (i) and to
		$(p_k^{(1)},\ldots,p_k^{(\ell)},p_k^{(0)})$ in each column $k$ in (ii).
		Each family consists of $\ell+1$ maps, with the identity last.
		Thus the lemma prescribes $\eta_L(\ell+1)$ Walsh reductions.
		
		In (ii), if the lemma selects position $i$, we reduce at $i$ in every
		column $k$, with the shift $h_k$ chosen for that column. If it merges
		$j$ into $j'$, we delete $j$ and keep $j'$ in every column.
		
		In (i) and (ii), the lemma keeps the identity map at each step. After each reduction, the position corresponding to this map on the new domain is $(0,0)$, which we rewrite as $0$. After completing the prescribed reduction and merging, only this position remains.
		The recursion for $\eta_r(b)$ gives
		$\eta_L(2)=L$, $\eta_1(\ell+1)=\ell$, and $\eta_L(\ell+1)\ge L$.
		
		\smallskip
		\noindent\emph{Proof of (i).}
		Let $E^{(0)}=S$ and $E^{(t+1)}=E^{(t)}(h_{t+1})$.
		At stage $t$, write $E=E^{(t)}$, $I=I_t$, and
		$\mathbf v=(v^{(j)}:E\to\Gamma)_{j\in I}$ for the family after
		the prescribed merges and reorderings.
		
		Suppose $q$ is merged into $p$ on $E^{(t)}$. By (F2), there is
		a fixed $c\in\Gamma$ such that $q(n)=p(n)c$ on $E^{(t)}$. Therefore,
		for any $f,g\in L^\infty(\mu)$, the two factors
		$U_{p(n)}f$ and $U_{q(n)}g$ can  be combined as
		\[
		(U_{p(n)}f)(U_{q(n)}g)=U_{p(n)}(f\,U_cg)
		\qquad(n\in E^{(t)}).
		\]
		Thus deleting $q$ and replacing $f$ by $f\,U_cg$ preserves the
		product, with $\|f\,U_cg\|_\infty\le\|f\|_\infty\|g\|_\infty$.
		
		Put
		\[
		A_N^{(t)}
		=\frac1{|\Phi_N|}\sum_{n\in\Phi_N\cap E}w(n)
		\int_X\prod_{j\in I}U_{v^{(j)}(n)}f_j\,d\mu.
		\]
		We prove by backward induction that
		\[
		\limsup_{N\to\infty}|A_N^{(t)}|\le\|w\|_{\Phi,\eta-t+1}
		\]
		for every choice of $h_1,\ldots,h_t\in\Z$,
		$\|f_j\|_\infty\le1$, and every weight $w$ supported on $E$ with
		$|w|\le1$ and admitting correlations along $\Phi$.
		
		At $t=\eta$, the only map is the identity, and hence
		\[
		A_N^{(\eta)}
		=\Bigl(\Eav_{n\in\Phi_N}w(n)\Bigr)\int_X f_0\,d\mu.
		\]
		Since $\bigl|\int_X f_0\,d\mu\bigr|\le1$,
		Lemma~\ref{lem:localseminorms} gives
		$\limsup_{N\to\infty}|A_N^{(\eta)}|\le\|w\|_{\Phi,1}$.
		Now fix $t<\eta$ and assume the bound at stage $t+1$.
		Let $i$ be the prescribed position, form $P_n$ as in
		Lemma~\ref{lem:walsh-adjoint-product}, and put $y_n=P_n^*1$.
		Then $\|y_n\|_2\le1$ and
		
		\begin{equation}\label{eq:walsh-bound}
			\begin{aligned}
				|A_N^{(t)}|
				=\left|\left\langle f_i,\Eav_{n\in\Phi_N}y_n\right\rangle\right|
				\le\left\|\Eav_{n\in\Phi_N}y_n\right\|_2 .
			\end{aligned}
		\end{equation}
		
		Fix $h\ge1$ and set $h_{t+1}=h$.
		Perform one Walsh reduction at position $i$ with shift $h$,
		obtaining $\mathbf q=\mathcal R_h^{(i)}(\mathbf v)$
		on $E^{(t+1)}=E(h)$.
		Since $\Delta_hw(n)=w(n)\overline{w(n+h)}$, we have
		$|\Delta_hw|\le1$ and $\Delta_hw=0$ outside $E(h)$.
		Expanding $\Delta_hw(n)=w(n)\overline{w(n+h)}$ shows
		that $\Delta_hw$ admits correlations along $\Phi$.
		Since $y_n=P_n^*1$, we have
		$\langle y_{n+h},y_n\rangle
		=\int_X P_nP_{n+h}^*1\,d\mu$. Averaging over $\Phi_N$ and applying
		\eqref{eq:filtered-adjoint-product} with $u=1$, we obtain
		\[
		\begin{aligned}
			\Eav_{n\in\Phi_N}\langle y_{n+h},y_n\rangle
			&=\Eav_{n\in\Phi_N}\int_X P_nP_{n+h}^*1\,d\mu \\
			&=\frac1{|\Phi_N|}\sum_{n\in\Phi_N\cap E(h)}\Delta_hw(n)
			\int_X\prod_{j\in I\setminus\{i\}}
			\bigl(U_{q^{(j,0)}(n)}f_j\bigr)
			\bigl(U_{q^{(j,1)}(n)}\overline{f_j}\bigr)\,d\mu .
		\end{aligned}
		\]
		After the prescribed merges, this is $A_N^{(t+1)}$ with $h_{t+1}=h$
		and weight $\Delta_hw$. By the induction hypothesis with $d=\eta-t\ge1$, we have
		\[
		\limsup_{N\to\infty}
		\left|\Eav_{n\in\Phi_N}\langle y_{n+h},y_n\rangle\right|
		\le\|\Delta_hw\|_{\Phi,d}.
		\]
		Applying Lemma~\ref{lem:scalar-adjoint} to $(y_n)$,  by
		\eqref{eq:walsh-bound},  H\"older's inequality and Lemma~\ref{lem:localseminorms}, we obtain
		
		\[
		\begin{aligned}
			\limsup_{N\to\infty}|A_N^{(t)}|^2
			&\le\limsup_{N\to\infty}\left\|\Eav_{n\in\Phi_N}y_n\right\|_2^2 
			\le\liminf_{H\to\infty}\Eav_{h\in[H]}\|\Delta_hw\|_{\Phi,d} \\
			&\le\left(\lim_{H\to\infty}\Eav_{h\in[H]}
			\|\Delta_hw\|_{\Phi,d}^{2^d}\right)^{1/2^d}
			=\|w\|_{\Phi,d+1}^2 .
		\end{aligned}
		\]
		This proves the estimate for stage $t$. Taking $t=0$ and $w=v$ gives
		(i), since the initial merges preserve the product.
		
		\smallskip
		\noindent\emph{Proof of (ii).}
		For each $k$, let $E_k^{(0)}=S_k$ and
		$E_k^{(t+1)}=E_k^{(t)}(h_{t+1,k})$ for $0\le t<\eta$.
		At stage $t$, write $E_k=E_k^{(t)}$ and let $I=I_t$ be the common
		ordered set of positions after the prescribed merges and reorderings.
		Write $\mathbf v_k=(v_k^{(j)}:E_k\to\Gamma)_{j\in I}$ for the
		resulting family in column $k$, and put
		\[
		A_{N,k}^{(t)}
		=\frac1{|\Phi_N|}\sum_{n\in\Phi_N\cap E_k}
		w_k(n)\prod_{j\in I}U_{v_k^{(j)}(n)}f_{j,k}.
		\]

		For $0\le t\le\eta$, let $Q(t)$ assert that $(A_{N,k}^{(t)})_{N,k}$
		satisfies \eqref{eq:C} for all shifts $h_{1,k},\ldots,h_{t,k}$,
		all  $\|f_{j,k}\|_\infty\le1$, and all weights
		$w_k(n)=\prod_{b=1}^{2^t m}W(n+a_{b,k})$ supported on $E_k^{(t)}$,
		where $a_{b,k}\in\Z$.
		
		We prove $Q(t)$ by backward induction. At $t=\eta$, the only map is the identity, and hence
		\[
		A_{N,k}^{(\eta)}
		=\Bigl(\Eav_{n\in\Phi_N}w_k(n)\Bigr)f_{0,k}.
		\]
		By Lemma~\ref{lem:base},
		$\bigl(\Eav_{n\in\Phi_N}w_k(n)\bigr)_{N,k\ge1}$
		satisfies \eqref{eq:C}.
		Since $\|f_{0,k}\|_2\le1$,
		\[
		\|A_{N,k}^{(\eta)}-A_{M,k}^{(\eta)}\|_2
		\le
		\left|\Eav_{n\in\Phi_N}w_k(n)
		-\Eav_{n\in\Phi_M}w_k(n)\right|.
		\]
		Then by a diagonal subsequence extraction, we obtain $Q(\eta)$.
		
		Fix $t<\eta$ and assume $Q(t+1)$. Let $i$ be the prescribed position
		for the next reduction. Form $P_{n,k}$ as in
		Lemma~\ref{lem:walsh-adjoint-product} with $\mathbf v_k$,
		$w_k$ and $(f_{j,k})_{j\in I}$. Then
		\[
		A_{N,k}^{(t)}=\Eav_{n\in\Phi_N}P_{n,k}f_{i,k}.
		\]
		Choose arbitrary shifts $h_k\in\Z$ and functions $u_k\in L^\infty(\mu)$
		with $\|u_k\|_\infty\le1$.
		For each $k$, set $h_{t+1,k}=h_k$ and perform one Walsh reduction
		at position $i$ with shift $h_k$, obtaining
		$\mathbf q_k=\mathcal R_{h_k}^{(i)}(\mathbf v_k)$
		on $E_k^{(t+1)}=E_k^{(t)}(h_k)$. Writing
		$w_k(n)=\prod_{b=1}^d W(n+t_{b,k})$, where $d=2^t m$, gives
		\[
		\Delta_{h_k}w_k(n)=
		\prod_{b=1}^d W(n+t_{b,k})W(n+t_{b,k}+h_k).
		\]
		This weight is supported on $E_k^{(t+1)}$ and is a product of
		$2^{t+1}m$ translates of $W$.
		
		By \eqref{eq:filtered-adjoint-product}, we have
		\[
		\begin{aligned}
			\Eav_{n\in\Phi_N}P_{n,k}P_{n+h_k,k}^*u_k
			&=\frac1{|\Phi_N|}\sum_{n\in\Phi_N\cap E_k^{(t+1)}}
			\Delta_{h_k}w_k(n) \\
			&\qquad\cdot\prod_{j\in I\setminus\{i\}}
			\bigl(U_{q_k^{(j,0)}(n)}f_{j,k}\bigr)
			\bigl(U_{q_k^{(j,1)}(n)}g_{j,k}\bigr),
		\end{aligned}
		\]
		where $g_{0,k}=u_k\overline{f_{0,k}}$ and $g_{j,k}=\overline{f_{j,k}}$
		for $j\in I\setminus\{0,i\}$. The norms of these functions do not exceed one. After the prescribed merges and reorderings, the right-hand side
		is $A_{N,k}^{(t+1)}$ for the weight $\Delta_{h_k}w_k$ and the functions indexed by $I_{t+1}$. By $Q(t+1)$, $
		\left(\Eav_{n\in\Phi_N}P_{n,k}P_{n+h_k,k}^*u_k\right)_{N,k\ge1}$ satisfies \eqref{eq:C} for every choice of
		$(h_k)_k$ and $(u_k)_k$. By Lemma~\ref{lem:walsh-adjoint-product}, $\|P_{n,k}u\|_2\le\|u\|_2$
		for $u\in L^2(\mu)$, and
		$\max\{\|P_{n,k}u\|_\infty,\|P_{n,k}^*u\|_\infty\}\le\|u\|_\infty$
		for $u\in L^\infty(\mu)$. Then by
		Lemma~\ref{lem:walsh} we obtain \eqref{eq:C} for
		$(A_{N,k}^{(t)})_{N,k\ge1}$. This proves $Q(t)$. At $t=0$ the
		prescribed merges preserve the original products, so $Q(0)$ gives (ii). This completes the proof of the lemma.
	\end{proof}

	\subsection{Nilpotent groups and norm convergence}\label{sec:groups}
	
	\begin{lemma}\label{lem:groupcubes}
		Let $s,D\ge1$, let $H$ be a countable group with
		$\gamma_{s+1}(H)=\{1_H\}$, and put $L=sD$.
		Then $H$ admits a local degree filtration $\mathcal F$ of length $L$
		such that for every $S\subseteq\Z$, $m\ge1$, $a_1,\ldots,a_m\in H$,
		and $p_1,\ldots,p_m:S\to\Z$ with $\deg_S p_i\le D$, 
		the map $g:S\to H$ defined by
		\[
		g(n)=a_1^{p_1(n)}\cdots a_m^{p_m(n)}
		\qquad(n\in S)
		\]
		belongs to $\mathcal F_L(S)$.
	\end{lemma}
	
	\begin{proof}
		Put $H_{(0)}=H$ and $H_{(i)}=\gamma_{\lceil i/D\rceil}(H)$ for $i\ge1$. Thus
		\[
		H_{((j-1)D+1)}=\cdots=H_{(jD)}=\gamma_j(H)\quad(1\le j\le s),
		\qquad H_{(i)}=\{1_H\}\quad(i>L).
		\]
		The lower central series satisfies $[\gamma_u(H),\gamma_v(H)]\subseteq \gamma_{u+v}(H)$
		for $u,v\ge1$ \cite[p.~466, footnote~1]{GT}. For $i,j\ge1$, since $\lceil i/D\rceil+\lceil j/D\rceil\ge\lceil(i+j)/D\rceil$,
		we have $[H_{(i)},H_{(j)}]\subseteq H_{(i+j)}$. This also holds if $i=0$ or
		$j=0$, since each $H_{(i)}$ is normal in $H$.
		
		For $k\ge1$ and $J\subseteq[k]$, define the upper face $V_J^k$
		and the element $a^{(J)}\in H^{\cube{k}}$ by
		\[
		V_J^k=\{\epsilon\in\cube{k}:\epsilon_j=1\text{ for every }j\in J\},
		\qquad
		(a^{(J)})_\epsilon=
		\begin{cases}
			a,&\epsilon\in V_J^k,\\
			1_H,&\epsilon\notin V_J^k .
		\end{cases}
		\]
		In particular, $V_\varnothing^k=\cube{k}$ and $a^{(\varnothing)}$ is
		constant. For $t\ge0$ use the cube group of \cite[Definition~6.3]{GT},
		\[
		\mathsf Q_t^k=\bigl\{a_1^{(J_1)}\cdots a_m^{(J_m)}:
		m\ge0,\ J_i\subseteq[k],\ a_i\in H_{(t+|J_i|)}
		\ (1\le i\le m)\bigr\}.
		\]
		The empty product is the identity, and $(a^{(J)})^{-1}=(a^{-1})^{(J)}$.
		Thus $\mathsf Q_t^k$ is a subgroup of $H^{\cube{k}}$, and
		$\mathsf Q_{t+1}^k\subseteq \mathsf Q_t^k$ since $H_{(i+1)}\subseteq H_{(i)}$.
		
		We identify $c\in H^{\cube{k+1}}$ with the pair $(x,y)$ given by
		$x_\epsilon=c_{(\epsilon,0)}$ and $y_\epsilon=c_{(\epsilon,1)}$.
		We claim that
		
		\begin{equation}\label{eq:cube-faces}
			\mathsf Q_t^{k+1}=\{(x,xz):x\in \mathsf Q_t^k,\ z\in \mathsf Q_{t+1}^k\}.
		\end{equation}

		For generators $a^{(I)}$ of $\mathsf Q_t^k$ and $b^{(J)}$ of $\mathsf Q_{t+1}^k$,
		the identity $V_I^k\cap V_J^k=V_{I\cup J}^k$ gives
		\[
		[a^{(I)},b^{(J)}]=[a,b]^{(I\cup J)}\in \mathsf Q_{t+1}^k,
		\]
		since $[a,b]\in H_{(2t+1+|I|+|J|)}\subseteq H_{(t+1+|I\cup J|)}$.
		The generators of $\mathsf Q_t^k$ are closed under inversion, so they
		normalize $\mathsf Q_{t+1}^k$. Thus $\mathsf Q_{t+1}^k$ is normal in $\mathsf Q_t^k$.
		
		For $J\subseteq[k]$, we have
		$V_J^{k+1}=V_J^k\times\{0,1\}$ and
		$V_{J\cup\{k+1\}}^{k+1}=V_J^k\times\{1\}$.
		As $J\subseteq[k]$ varies, the generators on $V_J^{k+1}$ and
		$V_{J\cup\{k+1\}}^{k+1}$ generate, respectively,
		\[
		\{(x,x):x\in\mathsf Q_t^k\},\qquad
		\{(\mathbf1,z):z\in\mathsf Q_{t+1}^k\},
		\]
		where $\mathbf1=(1_H,\ldots,1_H)$. By normality,
		$(\mathbf1,z)(x,x)=(x,x)(\mathbf1,x^{-1}zx)$ with
		$x^{-1}zx\in \mathsf Q_{t+1}^k$. Every product can therefore be written
		as $(x,x)(\mathbf1,z)=(x,xz)$, and every such pair belongs to
		$\mathsf Q_t^{k+1}$. This proves the claimed description of $\mathsf Q_t^{k+1}$.
		
		For $S\subseteq\Z$, recall that
		\[
		\mathcal Q_k(S)=\{(n,\mathbf h)\in\Z\times\Z^k:
		n+\epsilon\cdot\mathbf h\in S\ \text{for every }\epsilon\in\cube{k}\}.
		\]
		For $0\le r\le L$, set
		\[
		\mathcal F_r(S)=\left\{g:S\to H:
		\begin{array}{l}
			(g(n+\epsilon\cdot\mathbf h))_{\epsilon\in\cube{k}}\in \mathsf Q_{L-r}^k\\
			\text{for every }k\ge1\text{ and }(n,\mathbf h)\in\mathcal Q_k(S)
		\end{array}\right\}.
		\]
		It is clear that $\mathcal F_r(S)$
		is a subgroup of $H^S$. Since $\mathsf Q_{t+1}^k\subseteq \mathsf Q_t^k$, these
		subgroups satisfy $\mathcal F_0(S)\subseteq\cdots\subseteq\mathcal F_L(S)$.
		If $E\subseteq S$, then $\mathcal Q_k(E)\subseteq\mathcal Q_k(S)$,
		which gives \textup{(F1)}.
		
		For \textup{(F2)}, $H_{(L+1)}=\{1_H\}$ gives
		$\mathsf Q_L^1=\{(a,a):a\in H_{(L)}\}$. If $g\in\mathcal F_0(S)$ and $n,n'\in S$,
		then $(n,n'-n)\in\mathcal Q_1(S)$, so $(g(n),g(n'))\in \mathsf Q_L^1$.
		Hence $g(n)=g(n')$.
		
		For \textup{(F3)}, fix $1\le r\le L$, $g\in\mathcal F_r(S)$ and
		$u\in\Z$. Write $S(u)=\{m\in S:m+u\in S\}$. If
		$(n,\mathbf h)\in\mathcal Q_k(S(u))$, then for every $\epsilon\in\cube{k}$
		both $m_\epsilon:=n+\epsilon\cdot\mathbf h$ and $m_\epsilon+u$ lie in $S$.
		Thus $(n,(\mathbf h,u))\in\mathcal Q_{k+1}(S)$. Since
		$g\in\mathcal F_r(S)$, applying \eqref{eq:cube-faces} with $t=L-r$ gives
		\[
		(x,y):=
		\Bigl(
		(g(n+\epsilon\cdot\mathbf h))_{\epsilon\in\cube{k}},
		(g(n+\epsilon\cdot\mathbf h+u))_{\epsilon\in\cube{k}}
		\Bigr)
		\in\mathsf Q_{L-r}^{k+1}.
		\]	
		\[
		\bigl(D_ug(n+\epsilon\cdot\mathbf h)\bigr)_{\epsilon\in\cube{k}}
		=\bigl(g(n+\epsilon\cdot\mathbf h)^{-1}
		g(n+\epsilon\cdot\mathbf h+u)\bigr)_{\epsilon\in\cube{k}}
		\in\mathsf Q_{L-r+1}^k.
		\]
		Hence $D_ug\in\mathcal F_{r-1}(S(u))$, proving (F3).
		
		Finally, fix $a\in H$ and $p:S\to\Z$ with $\deg_S p\le D$.
		On any  $(n,\mathbf h)\in\mathcal Q_k(S)$, let $c_J\in\Z$
		be the coefficients in \eqref{eq:local-cube-expansion}. Since
		$\prod_{j\in J}\epsilon_j=\ind_{V_J^k}(\epsilon)$, we have
		\[
		\begin{aligned}
			\bigl(a^{p(n+\epsilon\cdot\mathbf h)}\bigr)_{\epsilon\in\cube{k}}
			=\prod_{\substack{J\subseteq[k]\\ |J|\le D}}
			\bigl(a^{c_J\ind_{V_J^k}(\epsilon)}\bigr)_{\epsilon\in\cube{k}}
			=\prod_{\substack{J\subseteq[k]\\ |J|\le D}}(a^{c_J})^{(J)}
			\in \mathsf Q_0^k,
		\end{aligned}
		\]
		because $a^{c_J}\in H=H_{(|J|)}$ for $|J|\le D$.
		Thus $a^p\in\mathcal F_L(S)$. Applying this to each $a_i^{p_i}$
		and using that $\mathcal F_L(S)$ is a subgroup gives
		$a_1^{p_1}\cdots a_m^{p_m}\in\mathcal F_L(S)$.
	\end{proof}
	
	\begin{lemma}\label{lem:wordpart}
		Let $G$ be a finitely generated group with a nilpotent subgroup $K$
		of finite index and class at most $s$, where $s\ge1$. Let
		$g_1,\ldots,g_\ell$ be the maps in \eqref{eq:word}, with
		integer-valued exponents $p_{i,j}$ on $\Z$ of formal degree at most
		$D$, where $D\ge1$. Put
		$H=\bigcap_{a\in G}aKa^{-1}$,$ d=[G:H]$,
		$q_{i,j}=\lfloor p_{i,j}/d\rfloor$ and  $M=\max\{d,2^{D+1}\}$.
		Let $\mathcal P$ consist of the nonempty cells of
		Lemma~\ref{lem:cubepart} for all the expressions $q_{i,j}$ with this
		value of $M$. Then $H$ is normal of finite index in $G$ and
		$\gamma_{s+1}(H)=\{1_G\}$.
		Let $\mathcal F$ be the filtration on $H$ from
		Lemma~\ref{lem:groupcubes}.
		Moreover, for every $C\in\mathcal P$ and $1\le i\le\ell$,
		there exists $c_{i,C}\in G$ such that the map
		\[
		g_{i,C}(n)=g_i(n)c_{i,C}^{-1}\qquad(n\in C)
		\]
		belongs to $\mathcal F_{sD}(C)$.
	\end{lemma}
	
	\begin{proof}
		The action of $G$ on the finite set $G/K$ by left multiplication has
		kernel $H=\bigcap_{g\in G}gKg^{-1}$. Thus $H$ is normal and has
		finite index in $G$. Since $H\le K$, we have
		$\gamma_{s+1}(H)\le \gamma_{s+1}(K)=\{1_G\}$. Also, $G/H$ has order $d$, so
		$a^d\in H$ for every $a\in G$.
		
		Let $v_1,\ldots,v_B$ list all expressions $v$ for which
		$\lfloor v\rfloor$ occurs in some $q_{i,j}=\lfloor p_{i,j}/d\rfloor$.
		Fix a nonempty cell $C=C_{\mathbf t}\in\mathcal P$, so that
		\[
		C=\left\{n\in\Z:
		\frac{t_b}{M}\le\{v_b(n)\}<\frac{t_b+1}{M}
		\text{ for every }1\le b\le B\right\}.
		\]
		Since $M\ge 2^{D+1}$, Lemma~\ref{lem:cubepart} gives
		$\deg_C q_{i,j}\le D$ for every $i,j$.
		
		For each $i,j$, choose $b$ such that $v_b=p_{i,j}/d$.
		By the definition of $C$, for every $n\in C$ we have
		\[
		\frac{dt_b}{M}
		\le p_{i,j}(n)-d q_{i,j}(n)
		=d\left\{\frac{p_{i,j}(n)}{d}\right\}
		<\frac{d(t_b+1)}{M}.
		\]
		The integer $p_{i,j}(n)-d q_{i,j}(n)$ therefore lies in a fixed
		half-open interval of length $d/M\le1$. Such an interval contains
		at most one integer. Since $C$ is nonempty, there is a unique
		$r_{i,j,C}\in\{0,\ldots,d-1\}$ such that
		\[
		p_{i,j}(n)=d q_{i,j}(n)+r_{i,j,C}\quad\text{for all~}n\in C.
		\]
		
		Fix $i$. Set $c_0=1_G$ and
		$c_j=a_{i,1}^{r_{i,1,C}}\cdots a_{i,j}^{r_{i,j,C}}$
		for $1\le j\le m_i$. We take $c_{i,C}=c_{m_i}$.
		Since $c_j=c_{j-1}a_{i,j}^{r_{i,j,C}}$, for every $n\in C$ we have
		\[
		\begin{aligned}
			g_i(n)c_{i,C}^{-1}
			=\prod_{j=1}^{m_i}
			\bigl(c_{j-1}a_{i,j}^{p_{i,j}(n)}c_j^{-1}\bigr)
			=\prod_{j=1}^{m_i}
			\bigl(c_{j-1}a_{i,j}^{d}c_{j-1}^{-1}\bigr)^{q_{i,j}(n)}.
		\end{aligned}
		\]
		Indeed, the adjacent factors $c_j^{-1}c_j$ cancel in the first
		product, and $p_{i,j}(n)-r_{i,j,C}=d q_{i,j}(n)$ gives the second
		equality.
		
		Since $a_{i,j}^d\in H$ and $H$ is normal in $G$,
		we have $c_{j-1}a_{i,j}^dc_{j-1}^{-1}\in H$. The exponents
		$q_{i,j}$ have degree at most $D$ on $C$, so
		Lemma~\ref{lem:groupcubes} gives
		$g_{i,C}\in\mathcal F_{sD}(C)$ for
		$g_{i,C}(n)=g_i(n)c_{i,C}^{-1}$.
	\end{proof}
	Now we prove the Theorem~\ref{thm:main}.
	\begin{proof}[Proof of Theorem~\ref{thm:main}]
		Without loss of generality, assume $\|f_i\|_\infty\le1$. Extend the exponents and the weight $w$ from $\N$ to $\Z$ as in
		Section~\ref{sec:weights}, retaining the same notation. Choose $s,D\ge1$ bounding, respectively,
		the class of a finite-index nilpotent subgroup of $G$ and the formal
		degrees of all exponents. Take $H,\mathcal P,g_{i,C},c_{i,C}$ from
		Lemma~\ref{lem:wordpart}. For each $C\in\mathcal P$, put
		$W_C=w\ind_C$ and $f_{i,C}=U_{c_{i,C}}f_i$. By
		Lemma~\ref{lem:cubepart}, $W_C$ is a $\{0,1\}$-valued generalized
		polynomial. Fix a F\o lner sequence $\Phi=(\Phi_N)$. Since
		$U_{g_{i,C}(n)}f_{i,C}=U_{g_i(n)}f_i$ for every $n\in C$, we have
		\[
		A_{N,C}:=\frac1{|\Phi_N|}\sum_{n\in\Phi_N\cap C}
		W_C(n)\prod_{i=1}^\ell U_{g_{i,C}(n)}f_{i,C}
		=\frac1{|\Phi_N|}\sum_{n\in\Phi_N\cap C}F(n).
		\]
		Apply Lemma~\ref{lem:filtered-arrays}(ii) to the $H$-action with
		$L=sD$. Take $W=W_C$ and $m=1$. For each $k\ge1$, set $S_k=C$ and
		$t_{1,k}=0$, and use the maps $(1_H,g_{1,C},\ldots,g_{\ell,C})$
		with the corresponding functions $(1,f_{1,C},\ldots,f_{\ell,C})$.
		Then $A_{N,k}=A_{N,C}$ for all $N,k\ge1$.
		Then \eqref{eq:C} gives
		$\|A_{N_j,C}-A_{M_j,C}\|_2\to0$ for every $N_j,M_j\to\infty$.
		Thus $(A_{N,C})_N$ is Cauchy in $L^2(\mu)$.
		Since $\mathcal P$ is finite,
		\[
		\Eav_{n\in\Phi_N}F(n)
		=\sum_{C\in\mathcal P}A_{N,C}
		\]
		also converges in $L^2(\mu)$.
		
		For any two F\o lner sequences $\Phi,\Psi$ in $\N$,
		the sequence $\Theta$ given by $\Theta_{2j-1}=\Phi_j$
		and $\Theta_{2j}=\Psi_j$ is also F\o lner.
		Convergence along $\Theta$ shows that the limits
		along $\Phi$ and $\Psi$ coincide. Write $F_\infty$ for
		the common limit. For each $H\ge1$, choose $a_H\in\N$ so that, with
		$I_H=\{a_H,\ldots,a_H+H-1\}$,
		\[
		\sup_{a\in\N}
		\left\|\frac1H\sum_{n=a}^{a+H-1}F(n)-F_\infty\right\|_2
		\le
		\left\|\Eav_{n\in I_H}F(n)-F_\infty\right\|_2+\frac1H.
		\]
		For each fixed $h\in\Z$,
		$|(I_H+h)\triangle I_H|/H\le 2|h|/H\to0$.
		Thus $(I_H)_{H\ge1}$ is a F\o lner sequence, so
		$\|\Eav_{n\in I_H}F(n)-F_\infty\|_2\to0$. Hence
		\[
		\lim_{H\to\infty}\sup_{a\in\N}
		\left\|\frac1H\sum_{n=a}^{a+H-1}F(n)-F_\infty\right\|_2=0.\qedhere
		\]
	\end{proof}
	
	\subsection{Classification and the matrix case}
	
	\begin{lemma}[Subgroup extension,
		{\cite[\S1, proof of the subgroup lemma]{BLfailure}}]\label{lem:BL-negative}
		Let $H$ be a subgroup of a countable group $G$, and let $T$ be a
		measure-preserving $H$-action on $(X,\mathcal X,\mu)$.
		There are a measure-preserving $G$-action $S$ on $(Y,\mathcal Y,\nu)$
		and a factor map $\pi$ from its restriction to $H$ onto $T$.
		In particular, for $a,b\in H$,  $n\in\Z$, $A\in\mathcal X$, and $E=\pi^{-1}A$, we have
		\[
		\nu(S_{a^n}E\cap S_{b^n}E)=\mu(T_{a^n}A\cap T_{b^n}A).
		\]
	\end{lemma}
	We have the following matrix form of Theorem~\ref{thm:main}.
	\begin{corollary}\label{prop:matrix}
		Let $m\ge2$ and let $K$ be a subgroup of the group $\mathrm{UT}_m(\Z)$
		of upper triangular integer matrices with all diagonal entries equal
		to one. Let $T$ be a measure-preserving $K$-action on a probability
		space $(X,\mathcal X,\mu)$. For $\ell\ge1$, suppose $A_1,\ldots,A_\ell:\N\to K$
		have generalized polynomial entries, and
		$w:\N\to\{0,1\}$ is a generalized polynomial.
		For all $f_1,\ldots,f_\ell\in L^\infty(\mu)$, the averages
		\[
		\Eav_{n\in\Phi_N}w(n)\prod_{i=1}^\ell U_{A_i(n)}f_i
		\]
		converge in $L^2(\mu)$ to the same $F_\infty$ for every F\o lner
		sequence $\Phi$ in $\N$. In particular,
		\[
		\lim_{H\to\infty}\sup_{a\in\N}
		\left\|\Eav_{n\in I(a,H)}w(n)\prod_{i=1}^\ell U_{A_i(n)}f_i
		-F_\infty\right\|_2=0.
		\]
	\end{corollary}
	\begin{proof}
		Write $G=\mathrm{UT}_m(\Z)$, let $E_{uv}$ be the matrix units,
		and let $I$ be the identity matrix. Every $A\in G$ has the factorization
		\[
		A=\prod_{u=m-1,\ldots,1}\ \prod_{v=u+1}^m(I+E_{uv})^{A_{uv}} .
		\]
		Indeed, $(I+E_{uv})^t=I+tE_{uv}$ for $u<v$ and $t\in\Z$.
		If a factor with row index $u$ precedes the factor with row index $u'$, then
		$v>u\ge u'$. Consequently, $E_{uv}E_{u'v'}=0$. The product is therefore
		$I+\sum_{u<v}A_{uv}E_{uv}=A$. Thus $G$ is finitely generated,
		and each $A_i(n)$ is a word of the form \eqref{eq:word} in this
		nilpotent group of class $m-1$.
		
		By Lemma~\ref{lem:BL-negative}, take a $G$-action $S$ on $(Y,\mathcal{Y},\nu)$
		and a factor map $\pi:(Y,\mathcal{Y},S|_K)\to(X,\mathcal{X},T)$. For each nonempty finite
		$B\subseteq\N$, let $F_B$ denote the average on $X$ over $B$.
		Since $A_i(n)\in K$, we have
		\[
		F_B\circ\pi
		=\Eav_{n\in B}w(n)\prod_{i=1}^{\ell}
		(f_i\circ\pi\circ S_{A_i(n)^{-1}}).
		\]
		Theorem~\ref{thm:main} gives both convergence assertions on $Y$.
		Since $\pi_*\nu=\mu$, the map $f\mapsto f\circ\pi$ preserves
		the $L^2$ norm and has closed image. Thus the common limit on $Y$
		is $F_\infty\circ\pi$ for some $F_\infty\in L^2(\mu)$. Then both conclusions on $X$ follow from
		\[
		\|F_B-F_\infty\|_{L^2(\mu)}
		=\|F_B\circ\pi-F_\infty\circ\pi\|_{L^2(\nu)}.
		\]
	\end{proof}
	\begin{lemma}[Milnor--Wolf and Bergelson--Leibman,
		{\cite[Theorem~4.8, p.~438]{Wolf}, \cite[\S1, part~\textup{(B)}]{BLfailure}}]
		\label{lem:growth-divergence}
		A finitely generated solvable group $H$ with no nilpotent subgroup of
		finite index has exponential growth. This means that for each finite
		symmetric generating set $B$ there is $c>1$ with
		$|\bigcup_{j=0}^m B^j|\ge c^m$ for all $m\ge1$, where $B^0=\{1_H\}$.
		If $H$ is a finitely generated solvable group of exponential growth,
		then for each sequence of integer
		intervals $[l_j,r_j)$ with $r_j-l_j\to\infty$ there exist a
		measure-preserving $H$-action $T$, elements $a,b\in H$ and a
		measurable set $A$ for which
		\[
		\frac{1}{r_j-l_j}\sum_{n=l_j}^{r_j-1}\mu(T_{a^n}A\cap T_{b^n}A)
		\]
		diverges as $j\to\infty$. The finite measure in \cite{BLfailure}
		can be normalized since divergence implies positive total mass.
	\end{lemma}
	
	\begin{proof}[Proof of Theorem~\ref{thm:class}]
		Taking $w=1$ and $\Phi_N=[N]$ in Theorem~\ref{thm:main} gives
		$(1)\Rightarrow(2)$. For $(2)\Rightarrow(3)$, take $g_1(n)=a^n$, $g_2(n)=b^n$ and
		$f_1=f_2=\ind_E$ in $(2)$. Since $U_g\ind_E=\ind_{T_gE}$, we obtain
		\[
		A_N:=\Eav_{n\in[N]}\ind_{T_{a^n}E\cap T_{b^n}E}
		\longrightarrow A \quad\text{in }L^2(\mu).
		\]
		Then we have
		\[
		\Eav_{n\in[N]}\mu(T_{a^n}E\cap T_{b^n}E)
		=\int_X A_N\,d\mu\longrightarrow\int_X A\,d\mu.
		\]
		
		For $(3)\Rightarrow(1)$, suppose that $G$ is not virtually nilpotent.
		Choose a solvable subgroup $H\le G$ of finite index. By Schreier's
		lemma, $H$ is finitely generated. Since every finite-index subgroup
		of $H$ also has finite index in $G$, $H$ is not virtually nilpotent.
		
		By Lemma~\ref{lem:growth-divergence} with $[l_j,r_j)=[1,j+1)$,
		there are an $H$-action $T$ on $(X,\mathcal X,\mu)$, elements $a,b\in H$, and
		a measurable set $A$ such that
		$\Eav_{n\in[N]}\mu(T_{a^n}A\cap T_{b^n}A)$ diverges.
		Lemma~\ref{lem:BL-negative} gives a $G$-action $S$ on $(Y,\mathcal Y,\nu)$
		and a measurable set $E$ such that for any $n\ge1$
		\[
		\nu(S_{a^n}E\cap S_{b^n}E)=\mu(T_{a^n}A\cap T_{b^n}A).
		\]
		Thus the averages in $(3)$ diverge for $S$ and $E$, which is a contradiction.
	\end{proof}

	\section{Universal weights and correlation sequences}\label{sec:multipliers}
	In this section, we prove nilsequence approximation for correlation
	sequences arising from generalized polynomial averages and
	characterize universal bounded weights in terms of convergence
	against nilsequences.
	\subsection{Basic nilsequence weights and restriction to a cell}
	Let $T$ be a measure-preserving action of a finitely generated virtually
	nilpotent group $G$ on a probability space $(X,\mathcal X,\mu)$.
	Fix maps $g_1,\ldots,g_\ell:\N\to G$ of the form \eqref{eq:word}
	and functions $f_1,\ldots,f_\ell\in L^\infty(\mu)$.
	For a bounded weight
	$v:\N\to\mathbb C$ and a nonempty finite set $B\subseteq\N$, denote
	\[
	A_B(v):=\frac{1}{|B|}\sum_{n\in B}
	v(n)\prod_{i=1}^{\ell}U_{g_i(n)}f_i.
	\]
	
	\begin{defn}
		Let $\mathcal V$ consist of all finite sums
		$\sum_{j=1}^m c_j\ind_{E_j}$, where $c_j\in\mathbb C$,
		$E_j\subseteq\N$, and each $\ind_{E_j}$ is a generalized polynomial. Write $\overline{\mathcal V}$ for the uniform closure of $\mathcal V$ in $\ell^\infty(\N)$.
		Then a sequence $v:\N\to\mathbb C$ with $\sup_{n\in\N}|v(n)|<\infty$ belongs to  $\overline{\mathcal V}$
		if and only if, for every $\varepsilon>0$, one can choose such a sum with
		\[
		\sup_{n\in\N}
		\left|v(n)-\sum_{j=1}^m c_j\ind_{E_j}(n)\right|<\varepsilon.
		\]
	\end{defn}
	
	We first extend the norm convergence result of Theorem~\ref{thm:main} to all
	weights in $\overline{\mathcal V}$, including bounded real-valued generalized polynomials and basic nilsequences. We then bound
	$\|b\ind_C\|_{\Phi,q}$ in terms of $\|b\|_{\Phi,q}$ for each cell
	$C$ of the partition in Lemma~\ref{lem:cubepart}.
	
	\begin{lemma}\label{lem:basicweights}
		Every bounded real generalized polynomial and every basic nilsequence
		on $\N$ belongs to $\overline{\mathcal V}$.
		For each $v\in\overline{\mathcal V}$, the averages $A_{\Phi_N}(v)$
		converge in $L^2(\mu)$ to the same limit $F_v$ for all F\o lner
		sequences $\Phi$ in $\N$. In particular,
		\[
		\lim_{H\to\infty}\sup_{a\in\N}
		\|A_{I(a,H)}(v)-F_v\|_2=0.
		\]
	\end{lemma}
	
	\begin{proof}
		First let $b$ be a generalized polynomial with $0\le b(n)<1$.
		For each integer $M\ge1$, partition $\N$ into the sets
		\[
		E_{j,M}=\{n\in\N:j/M\le b(n)<(j+1)/M\},
		\qquad 0\le j<M.
		\]
		For each $j$, the indicator function $n\mapsto\ind_{E_{j,M}}(n)$
		is a generalized polynomial, since
		\[
		\ind_{E_{j,M}}(n)
		=\left\lfloor b(n)-\frac{j}{M}\right\rfloor
		-\left\lfloor b(n)-\frac{j+1}{M}\right\rfloor.
		\]
		Put $b_M=\sum_{j=0}^{M-1}(j/M)\ind_{E_{j,M}}$. On $E_{j,M}$ we have
		$b_M(n)=j/M$, so $0\le b(n)-b_M(n)<1/M$ for every $n$.
		Thus $b_M\in\mathcal V$ and
		$\lim_{M\to\infty}\sup_{n\in\N}|b_M(n)-b(n)|=0$.
		
		Now let $b:\N\to\mathbb R$ be a generalized polynomial with
		$\sup_{n\in\N}|b(n)|<\infty$. Put
		$R=1+\sup_{n\in\N}|b(n)|$ and $u(n)=(b(n)+R)/(2R)$.
		Since $0<u(n)<1$ for every $n\in\N$, we have
		$u\in\overline{\mathcal V}$. As $\ind_\N\in\mathcal V$ and
		$b(n)=2R\,u(n)-R\ind_\N(n)$ for all $n\in\N$,
		we obtain $b\in\overline{\mathcal V}$.
		For a basic nilsequence $\xi$, the sequences
		$n\mapsto\operatorname{Re}\xi(n)$ and $n\mapsto\operatorname{Im}\xi(n)$
		are uniform limits of bounded real generalized polynomials by
		\cite[\S2, last paragraph]{Lnil}. Hence both belong to
		$\overline{\mathcal V}$. Since
		$\xi(n)=\operatorname{Re}\xi(n)+\mathrm i\operatorname{Im}\xi(n)$
		for every $n\in\N$, we conclude that $\xi\in\overline{\mathcal V}$.
		
		Fix $v\in\overline{\mathcal V}$ and let $\Phi,\Psi$ be any two
		F\o lner sequences in $\N$. Put $C=\prod_{i=1}^{\ell}\|f_i\|_\infty$.
		For $u\in\mathcal V$, the bound $\|A_B(v-u)\|_2\le C\|v-u\|_\infty$
		for every nonempty finite $B\subseteq\N$ gives
		\[
		\|A_{\Phi_N}(v)-A_{\Psi_M}(v)\|_2
		\le 2C\|v-u\|_\infty+\|A_{\Phi_N}(u)-A_{\Psi_M}(u)\|_2 .
		\]
		The last term tends to zero as $N,M\to\infty$ by linearity and
		Theorem~\ref{thm:main}. Since $u$ can be arbitrarily close to $v$, it follows that the left-hand side tends to zero. With $\Psi=\Phi$ this gives
		the Cauchy criterion in $L^2(\mu)$, and with arbitrary $\Phi,\Psi$
		it gives equality of the limits. Let $F_v$ be the common $L^2(\mu)$ limit along all F\o lner sequences.
		If convergence on intervals were not uniform in the initial point,
		there would exist $\varepsilon>0$ and intervals
		$I_j=\{a_j,\ldots,a_j+H_j-1\}$ with $a_j\in\N$ and $H_j\to\infty$
		such that $\|A_{I_j}(v)-F_v\|_2\ge\varepsilon$ for every $j$.
		Since $H_j\to\infty$, the intervals $I_j$ form a F\o lner sequence.
		Hence $\|A_{I_j}(v)-F_v\|_2\to0$, contradicting the choice of $I_j$. Then
		\[
		\lim_{H\to\infty}\sup_{a\in\N}
		\|A_{I(a,H)}(v)-F_v\|_2=0.\qedhere
		\]
	\end{proof}
	
	We use the following result to handle the weights restricted to a given partition cell. The function is allowed to have a finite number of discontinuities, including discontinuities located at atoms of the limiting measure.
	
	\begin{lemma}
		\label{lem:cutlaw}
		Let $v:\Z\to\mathbb R$ be a generalized polynomial. Then
		there is a Borel probability $\sigma_v$ on $\mathbb T$ such that for
		every bounded Borel $F:\mathbb T\to\mathbb C$ with finitely many
		discontinuities and every F\o lner sequence $\Phi$ in $\N$,
		\[
		\lim_{N\to\infty}\Eav_{n\in\Phi_N}F(\{v(n)\})=\int_{\mathbb T}F\,d\sigma_v .
		\]
	\end{lemma}
	\begin{proof}
		By Lemma~\ref{lem:ppnil}, there exist a  nilmanifold $Y$
		with Haar measure $m_Y$, an ergodic translation
		$R:Y\to Y$, a point $y\in Y$, and a bounded piecewise polynomial
		$J:Y\to\mathbb R$ such that $\{v(n)\}=J(R^ny)$ for all $n\in\Z$.
		Let $V(z)=J(z)\bmod 1$ and define $\sigma_v(E)=m_Y(V^{-1}E)$ for
		Borel sets $E\subseteq\mathbb T$. For each discontinuity $t$ of $F$,
		write $A_t=V^{-1}(\{t\})$ and choose $t_0\in[0,1)$ representing $t$.
		Then $A_t$ is the union of the level sets $J^{-1}(\{t_0+k\})$,
		$k\in\Z$.
		Since $J$ is bounded, there are only finitely many such sets. According to the coordinate description in Section~\ref{sec:nilprelim}, the boundary of each set has measure zero. Hence $m_Y(\partial A_t)=0$.
		Let $D_F$ be the finite set of discontinuities of $F$.
		
		Now take $z$ where $J$ is continuous and
		$z\notin\bigcup_{t\in D_F}\partial A_t$.
		If $V(z)\notin D_F$, then $F\circ V$ is continuous at $z$.
		If $V(z)=t\in D_F$, then
		$z\in A_t\setminus\partial A_t\subseteq\operatorname{int}(A_t)$.
		Hence $V=t$ on a neighborhood of $z$, so $F\circ V$
		is constant there. Thus $F\circ V$ is continuous
		$m_Y$-almost everywhere.
		By Lemma~\ref{lem:nilequid},
		\[
		\lim_{N\to\infty}\Eav_{n\in\Phi_N}F(\{v(n)\})
		=\int_Y F(V(z))\,dm_Y(z)
		=\int_{\mathbb T}F\,d\sigma_v.\qedhere
		\]
	\end{proof}
	
	\begin{lemma}\label{lem:mult}
		Use the notation of Lemma~\ref{lem:cubepart} for expressions of
		formal degree at most $D$. Fix a nonempty cell
		\[
		C=C_{\mathbf t}
		=\left\{n\in\Z:
		\frac{t_i}{M}\le\{v_i(n)\}<\frac{t_i+1}{M}
		\text{ for }1\le i\le B\right\}.
		\]
		Then for every integer $q>D$ and every $\varepsilon>0$, there exists
		$A=A(C,q,\varepsilon)\ge1$ such that
		\[
		\|b\ind_C\|_{\Phi,q}\le A\|b\|_{\Phi,q}+\varepsilon
		\]
		for every $b:\Z\to\mathbb C$ with $\|b\|_\infty\le1$ and every
		F\o lner sequence $\Phi$ in $\N$ along which each of $b$ and
		$b\ind_C$ admits correlations.
	\end{lemma}
	
	\begin{proof}
		Order the bracket components $v_1,\ldots,v_B$, together with their
		indices $t_1,\ldots,t_B$, so that $j<i$ whenever $\lfloor v_j\rfloor$
		occurs in $v_i$. Put $C_0=\Z$, $b_0=b$, and for $1\le i\le B$ set
		\[
		I_i=[t_i/M,(t_i+1)/M),\qquad
		C_i=\{n\in C_{i-1}:\{v_i(n)\}\in I_i\},\qquad
		b_i=b\ind_{C_i}.
		\]
		Then $C_B=C$ and $b_B=b\ind_C$.
		
		Let $\mathcal B=\{b_0,\ldots,b_B,e(v_1),\ldots,e(v_B)\}$.
		Consider all products
		$u(n)=\prod_{j=1}^m a_j(n+h_j)$,
		where $m\ge1$, $h_j\in\Z$, and each $a_j$ is either a member of
		$\mathcal B$ or its complex conjugate. These products form a countable
		family of bounded sequences. By a diagonal argument, choose a
		subsequence $\Psi$ of $\Phi$ such that
		$\lim_{N\to\infty}\Eav_{n\in\Psi_N}u(n)$ exists for every such $u$.
		
		Put $p=2^q$. We prove by induction on $i$ that for every $\eta>0$
		there is a constant $K_i(\eta)\ge1$, independent of $b$ and $\Phi$,
		such that
		\[
		\|b_i\|_{\Psi,q}\le K_i(\eta)\|b_0\|_{\Psi,q}+\eta.
		\]
		For $i=0$, take $K_0(\eta)=1$. Fix $i\ge1$ and suppose the estimate
		holds for $i-1$ at every $\eta>0$.
		
		If $\lfloor v_j\rfloor$ occurs in $v_i$, then $j<i$ and
		$C_{i-1}\subseteq\{m\in\Z:\{v_j(m)\}\in I_j\}$.
		Applying Lemma~\ref{lem:cubepart} to $v_i$ with these intervals,  we have
		$\deg_{C_{i-1}}v_i\le D$.
		Fix $r\in\Z$ and $(n,\mathbf h)\in\Z\times\Z^q$.
		For $\omega\in\cube{q}$ put $m_\omega=n+\omega\cdot\mathbf h$. Then
		\[
		\prod_{\omega\in\cube{q}}
		\mathcal C^{|\omega|}\bigl(b_{i-1}(m_\omega)e(rv_i(m_\omega))\bigr)
		=
		\prod_{\omega\in\cube{q}}\mathcal C^{|\omega|}b_{i-1}(m_\omega).
		\]
		Indeed, if $\{m_\omega:\omega\in\cube{q}\}\subseteq C_{i-1}$, then by
		$\deg_{C_{i-1}}v_i\le D<q$, we obtain
		\[
		\prod_{\omega\in\cube{q}}\mathcal C^{|\omega|}e(rv_i(m_\omega))
		=
		e\!\left(r\sum_{\omega\in\cube{q}}(-1)^{|\omega|}v_i(m_\omega)\right)
		=1.
		\]
		Otherwise, $m_{\omega_0}\notin C_{i-1}$ for some $\omega_0\in\cube{q}$.
		Thus $b_{i-1}(m_{\omega_0})
		=b(m_{\omega_0})\ind_{C_{i-1}}(m_{\omega_0})=0$,
		and then both products in the first display are zero.
		By the definition of the seminorm,
		\[
		\|b_{i-1}e(rv_i)\|_{\Psi,q}=\|b_{i-1}\|_{\Psi,q}.
		\]
		
		Let $\sigma_{v_i}$ be the probability measure on $\mathbb T$ given
		by Lemma~\ref{lem:cutlaw} with $v=v_i$. Along the chosen subsequence
		$\Psi$,  $|\{n\in\Psi_N:s\le\{v_i(n)\}<t\}|/|\Psi_N|$
		tends to $\sigma_{v_i}([s,t))$ for every $0\le s<t\le1$.
		Fix $\eta>0$ and regard $I_i$ as an arc of $\mathbb T$. By density
		of trigonometric polynomials in $L^p(\sigma_{v_i})$, choose
		$P(t)=\sum_r c_r e(rt)$ such that
		$\|\ind_{I_i}-P\|_{L^p(\sigma_{v_i})}<\eta/2$.
		Since $b_i(n)=b_{i-1}(n)\ind_{I_i}(\{v_i(n)\})$, we have
		\[
		z(n):=b_i(n)-b_{i-1}(n)P(v_i(n))
		=b_{i-1}(n)(\ind_{I_i}-P)(\{v_i(n)\}).
		\]
		Expanding $P$, we see that any finite product formed by translations of $z$ and
		$\bar z$ can be expressed as a finite linear combination of the sequence $u$ above.
		Hence $z$ admits correlations along $\Psi$.
		Fix $\mathbf h$ and $\omega\in\cube{q}$.
		Change variables
		$m=n+\omega\cdot\mathbf h$ and cancel the terms on
		$\Psi_N\cap(\Psi_N+\omega\cdot\mathbf h)$. Then
		\[
		\begin{aligned}
			\left|\Eav_{n\in\Psi_N}|z(m_\omega)|^p
			-\Eav_{m\in\Psi_N}|z(m)|^p\right|
			&=\frac{1}{|\Psi_N|}
			\left|\sum_{m\in\Psi_N+\omega\cdot\mathbf h}|z(m)|^p
			-\sum_{m\in\Psi_N}|z(m)|^p\right|\\
			&\le \|z\|_\infty^p
			\frac{|(\Psi_N+\omega\cdot\mathbf h)\triangle\Psi_N|}{|\Psi_N|}
			\longrightarrow 0
			\quad\text{as~}N\to\infty.
		\end{aligned}
		\]		
		For fixed $\mathbf h$, H\"older's inequality gives
		\[
		\begin{aligned}
			\left|
			\lim_{N\to\infty}\Eav_{n\in\Psi_N}
			\prod_{\omega\in\cube{q}}\mathcal C^{|\omega|}z(m_\omega)
			\right|
			&\le
			\prod_{\omega\in\cube{q}}
			\left(
			\limsup_{N\to\infty}
			\Eav_{m\in\Psi_N+\omega\cdot\mathbf h}|z(m)|^p
			\right)^{1/p}\\
			&=\limsup_{N\to\infty}\Eav_{m\in\Psi_N}|z(m)|^p .
		\end{aligned}
		\]
		The equality follows from the F\o lner estimate above and
		$|\cube{q}|=p$.
		Since this bound is independent of $\mathbf h$, averaging over
		$\mathbf h\in[H]^q$ gives
		\[
		\begin{aligned}
			\|z\|_{\Psi,q}^p
			&=\lim_{H\to\infty}
			\left|
			\frac{1}{H^q}\sum_{\mathbf h\in[H]^q}
			\lim_{N\to\infty}\Eav_{n\in\Psi_N}
			\prod_{\omega\in\cube{q}}\mathcal C^{|\omega|}z(m_\omega)
			\right|\\
			&\le \limsup_{N\to\infty}\Eav_{n\in\Psi_N}|z(n)|^p\\
			&\le \int_{\mathbb T}|\ind_{I_i}(t)-P(t)|^p\,d\sigma_{v_i}(t)
			<(\eta/2)^p .
		\end{aligned}
		\]
		The second inequality uses
		$|z(n)|\le |(\ind_{I_i}-P)(\{v_i(n)\})|$ and
		Lemma~\ref{lem:cutlaw}, since $|\ind_{I_i}-P|^p$ is continuous
		except possibly at the endpoints of $I_i$.
		
		Put $K=\max\{1,\sum_r|c_r|\}$. Expand $P$ in the identity
		$b_i=z+b_{i-1}P(v_i)$. The triangle inequality and the preceding
		seminorm identity for each frequency $r$ give
		\[
		\|b_i\|_{\Psi,q}
		\le \|z\|_{\Psi,q}+\sum_r|c_r|\,\|b_{i-1}\|_{\Psi,q}
		\le \eta/2+K\|b_{i-1}\|_{\Psi,q}.
		\]
		By taking the parameter in the inductive hypothesis as  $\eta/(2K)$, the desired estimate can be obtained, where $K_i(\eta)=K K_{i-1}(\eta/(2K))$.
		Since the choice of $P$ uses only $v_i,I_i,q,\eta$, then $K_i(\eta)$
		is independent of $b$ and $\Phi$.
		
		Finally, take $i=B$ and $\eta=\varepsilon$. Since $b_0=b$ and
		$b_B=b\ind_C$ admit correlations along $\Phi$,
		Lemma~\ref{lem:localseminorms} gives
		\[
		\|b\ind_C\|_{\Phi,q}
		=\|b_B\|_{\Psi,q}
		\le K_B(\varepsilon)\|b_0\|_{\Psi,q}+\varepsilon
		=K_B(\varepsilon)\|b\|_{\Phi,q}+\varepsilon.
		\]
		This proves the lemma with $A=K_B(\varepsilon)$.
	\end{proof}
	
	\subsection{Nilsequence approximation}
	
	\begin{lemma}[Frantzikinakis--Host,
		{\cite[Theorem~3.10]{FH}}]\label{lem:fh-end}
		Let $q\ge2$ be an integer and let $a:\N\to\mathbb C$ be a bounded sequence.
		Assume the following conditions, with $\Phi$ ranging over
		F\o lner sequences in $\N$.
		\begin{enumerate}
			\item For every basic $(q-1)$-step nilsequence $\xi$ there is
			$L_\xi\in\mathbb C$ such that for every $\Phi$,
			\[
			\lim_{N\to\infty}\Eav_{n\in\Phi_N}a(n)\overline{\xi(n)}=L_\xi .
			\]
			\item For every $\eta>0$ there exists $K_\eta<\infty$ such that
			for all $b\in\ell^\infty(\N)$,
			\[
			\sup_\Phi\limsup_{N\to\infty}
			\left|\Eav_{n\in\Phi_N}a(n)\overline{b(n)}\right|
			\le K_\eta\|b\|_{U^q(\N)}+\eta\|b\|_\infty .
			\]
		\end{enumerate}
		Then for each $\delta>0$ there is a basic $(q-1)$-step nilsequence
		$\psi$ with $\|\psi\|_\infty\le\|a\|_\infty$ and
		\[
		\sup_\Phi\limsup_{N\to\infty}
		\left(\Eav_{n\in\Phi_N}|a(n)-\psi(n)|^2\right)^{1/2}\le\delta .
		\]
	\end{lemma}
	
	\begin{proof}
		Basic nilsequences are closed under complex conjugation, and
		$\|\overline{b}\|_{U^q(\N)}=\|b\|_{U^q(\N)}$.
		Thus (1) and (2) are precisely $(q-1)$-regularity and
		$q$-anti-uniformity in \cite[\S\S3.3--3.4]{FH}.
		In \cite[\S2.1.2]{FH}, the term nilsequence denotes a basic
		nilsequence in the terminology of this paper.
		Apply \cite[Theorem~3.10]{FH} with $d=1$ and $k=q$.
		The conclusion follows from the definition in
		\cite[\S2.4, (2.7)]{FH}, with averages over all
		F\o lner sequences as in \cite[\S2.1.3]{FH}.
	\end{proof}
	
	Now we prove the Theorem~\ref{thm:nilapprox}.
	\begin{proof}[Proof of Theorem~\ref{thm:nilapprox}]
		\noindent\textup{(i)}
		If $D=0$, then $g_i(n)=g_i(1)$ for all $i,n$, so $a(n)=a(1)$.
		Take $k=0$ and, for every $\varepsilon>0$, put
		$\mathcal N_\varepsilon(n)=a(1)$ and $e_\varepsilon(n)=0$.
		This gives \textup{(i)} for $D=0$.
		
		Suppose $D\ge1$. Put $L=sD$, $k=\eta_L(\ell+1)$, and $q=k+1$.
		By  $\eta_L(\ell+1)\ge L$ in the proof of
		Lemma~\ref{lem:filtered-arrays}, we have $q>L=sD\ge D$.
		We now verify the two conditions of Lemma~\ref{lem:fh-end}.
		
		For condition~(1) of Lemma~\ref{lem:fh-end}, fix a basic nilsequence
		$\xi$ of finite step. Its conjugate $\overline\xi$ is also a basic
		nilsequence. By Lemma~\ref{lem:basicweights}, there is
		$F_{\overline\xi}\in L^2(\mu)$ such that
		$A_{\Phi_N}(\overline\xi)\to F_{\overline\xi}$ in $L^2(\mu)$
		for every F\o lner sequence $\Phi$. Hence
		\[
		\Eav_{n\in\Phi_N}a(n)\overline{\xi(n)}
		=\int_X f_0 A_{\Phi_N}(\overline\xi)\,d\mu
		\longrightarrow \int_X f_0 F_{\overline\xi}\,d\mu .
		\]
		The limit is independent of $\Phi$. In particular, condition~(1)
		holds for every basic $(q-1)$-step nilsequence.
		
		For condition~(2), fix $\eta>0$. Let $H$ and the finite partition
		$\mathcal P$ be as in Lemma~\ref{lem:wordpart}. For each
		$C\in\mathcal P$, write $g_i(n)=g_{i,C}(n)c_{i,C}$ on $C$, where
		$g_{i,C}\in\mathcal F_L(C)$ and $c_{i,C}\in G$. Then
		\[
		a(n)=\int_X f_0\prod_{i=1}^{\ell}
		U_{g_{i,C}(n)}(U_{c_{i,C}}f_i)\,d\mu
		\qquad(n\in C\cap\N).
		\]
		
		Fix a F\o lner sequence $\Phi$ and a function
		$b:\N\to\mathbb C$ with $\|b\|_\infty\le1$. Extend $b$ by zero
		to $\Z$. Choose a subsequence along which
		$|\Eav_{n\in\Phi_N}a(n)\overline{b(n)}|$ tends to its limsup.
		By a diagonal argument, pass to a further subsequence $\Psi$ along
		which $b$ and all $b\ind_C$, $C\in\mathcal P$, admit correlations.
		
		On each cell $C$, apply Lemma~\ref{lem:filtered-arrays}\textup{(i)}
		with the maps $1_H,g_{1,C},\ldots,g_{\ell,C}$ and the weight
		$\overline b\,\ind_C$. We obtain
		\[
		\limsup_{N\to\infty}
		\left|\frac1{|\Psi_N|}\sum_{n\in\Psi_N\cap C}
		a(n)\overline{b(n)}\right|
		\le \|\overline b\,\ind_C\|_{\Psi,q}
		=\|b\ind_C\|_{\Psi,q}.
		\]
		Since $q>D$, Lemma~\ref{lem:mult} gives
		\[
		\|b\ind_C\|_{\Psi,q}
		\le A(C,q,\eta/|\mathcal P|)\|b\|_{\Psi,q}
		+\frac{\eta}{|\mathcal P|}.
		\]
		Put $K_\eta=\sum_{C\in\mathcal P}A(C,q,\eta/|\mathcal P|)$.
		Summing over the cells, we obtain
		\[
		\begin{aligned}
			\limsup_{N\to\infty}
			\left|\Eav_{n\in\Phi_N}a(n)\overline{b(n)}\right|
			&=\lim_{N\to\infty}
			\left|\Eav_{n\in\Psi_N}a(n)\overline{b(n)}\right|\\
			&\le \sum_{C\in\mathcal P}\|b\ind_C\|_{\Psi,q}\\
			&\le K_\eta\|b\|_{\Psi,q}+\eta
			\le K_\eta\|b\|_{U^q(\N)}+\eta.
		\end{aligned}
		\]
		The constant $K_\eta$ is independent of $b$ and $\Phi$. Applying
		the estimate to $b/\|b\|_\infty$ when $b\ne0$ and taking the
		supremum over $\Phi$, we obtain
		\[
		\sup_\Phi\limsup_{N\to\infty}
		\left|\Eav_{n\in\Phi_N}a(n)\overline{b(n)}\right|
		\le K_\eta\|b\|_{U^q(\N)}+\eta\|b\|_\infty.
		\]
		This estimate holds for every bounded sequence $b$, therefore condition (2) is proved.
		
		Given $\varepsilon>0$, apply Lemma~\ref{lem:fh-end} with
		$\delta=\sqrt{\varepsilon}$. Since $q-1=k$, we obtain a basic
		$k$-step nilsequence $\mathcal N_\varepsilon$ with
		$\|\mathcal N_\varepsilon\|_\infty\le\|a\|_\infty\le1$.
		Putting $e_\varepsilon=a-\mathcal N_\varepsilon$, we have
		\[
		\sup_\Phi\limsup_{N\to\infty}
		\Eav_{n\in\Phi_N}|e_\varepsilon(n)|^2\le\varepsilon.
		\]
		It remains to be shown that the average $\Eav_{n\in\Phi_N}|e_\varepsilon(n)|^2$
		converges, and that the limit is independent of the choice of the F\o lner sequence $\Phi$.
		
		\smallskip
		\noindent\textup{(ii)}
		Fix a basic nilsequence $\xi$ of finite step. On $X\times X$, let
		$\widetilde T_g(x,y)=(T_gx,T_gy)$ and
		$\widetilde U_gF=F\circ\widetilde T_{g^{-1}}$.
		For $0\le i\le\ell$, put $F_i(x,y)=f_i(x)\overline{f_i(y)}$. Then
		\[
		|a(n)|^2=\int_{X\times X}F_0
		\prod_{i=1}^{\ell}\widetilde U_{g_i(n)}F_i\,d(\mu\otimes\mu).
		\]
		Applying Theorem~\ref{thm:main} on $X\times X$ with weight $1$
		and integrating against $F_0$ shows that
		$\Eav_{n\in\Phi_N}|a(n)|^2$ converges.
		The calculation with $A_{\Phi_N}(\overline\xi)$ above applies
		for every $D\ge0$ and shows that
		$\Eav_{n\in\Phi_N}a(n)\overline{\xi(n)}$ converges.
		Also, $|\xi|^2$ is a basic nilsequence, so
		$\Eav_{n\in\Phi_N}|\xi(n)|^2$ converges by
		Lemma~\ref{lem:nilequid}.
		All three limits are independent of the F\o lner sequence $\Phi$.
		Since
		\[
		|a-\xi|^2=|a|^2-2\operatorname{Re}(a\overline\xi)+|\xi|^2,
		\]
		there exists $L_\xi\ge0$ such that
		\[
		\lim_{N\to\infty}\Eav_{n\in\Phi_N}|a(n)-\xi(n)|^2=L_\xi
		\]
		for every F\o lner sequence $\Phi$ in $\N$.
		This proves \textup{(ii)}.
		
		To complete \textup{(i)}, take $\xi=\mathcal N_\varepsilon$ in
		\textup{(ii)}. For every F\o lner sequence $\Phi$, by the limsup bound above, we have
		\[
		\lim_{J\to\infty}\Eav_{n\in\Phi_J}|e_\varepsilon(n)|^2
		=L_{\mathcal N_\varepsilon}\le\varepsilon.
		\]
		For any $M_j<N_j$ in $\N$ with
		$N_j-M_j\to\infty$, the intervals $[M_j,N_j)\cap\Z$ form a
		F\o lner sequence. Therefore, the squared average of the errors along these intervals all converge to the same value $L_{\mathcal N_\varepsilon}$. Hence
		\[
		\lim_{N-M\to\infty}\frac1{N-M}
		\sum_{n=M}^{N-1}|e_\varepsilon(n)|^2
		=L_{\mathcal N_\varepsilon}\le\varepsilon.\qedhere
		\]
	\end{proof}
	
	\subsection{The universal weight criterion}
	
	\begin{proof}[Proof of Theorem~\ref{thm:goodweights}]
		For \textup{(ii)}$\Rightarrow$\textup{(iii)}, define the
		$\Z$-action $T_a=S^{-a}$ for $a\in\Z$, and take
		$g_j(n)=c_jn$.
		Then $U_{g_j(n)}f_j=f_j\circ S^{c_jn}$, so multiplying by $f_0$ and integrating gives \textup{(iii)}.
		
		For \textup{(iii)}$\Rightarrow$\textup{(i)}, fix $m\ge1$.
		By \cite[Proposition~2.3]{FH} with $d=1$ and $s=m$, the
		condition \textup{(iii)} implies that, for every basic nilsequence
		$\xi$ of step at most $m$, 
		$\Eav_{n\in\Phi_N}w(n)\xi(n)$ converge to the same limit
		along any F\o lner sequence $\Phi$ in $\N$.
		Since $m$ is arbitrary, this proves \textup{(i)}.
		
		For \textup{(i)}$\Rightarrow$\textup{(ii)}, without loss of generality, assume $|w|\le1$ and
		$\|f_i\|_\infty\le1$. Put $V_n=\prod_{i=1}^{\ell}U_{g_i(n)}f_i$.
		For nonempty finite $B\subseteq\N$ write
		$A_B(w)=\Eav_{n\in B}w(n)V_n$ and
		$K_B(x,y)=\Eav_{n\in B}V_n(x)\overline{V_n(y)}$.
		For the diagonal action $T_g\times T_g$ and the functions
		$(x,y)\mapsto f_i(x)\overline{f_i(y)}$, By Theorem~\ref{thm:main}
		with weight $1$, we have $K_{\Phi_N}\to K$ in $L^2(\mu\otimes\mu)$
		with the same $K$ for every F\o lner sequence $\Phi$.
		
		Fix $\varepsilon>0$. The intervals $[H]=\{1,\ldots,H\}$ form a F\o lner
		sequence, so we may choose $H$ with $\|K_{[H]}-K\|_2<\varepsilon^2/2$.
		Take any two F\o lner sequences $\Phi,\Theta$ and write $B=\Phi_N$,
		$C=\Theta_M$. For all sufficiently large $N,M$, each $S\in\{B,C\}$
		satisfies $\|K_S-K_{[H]}\|_2\le\|K_S-K\|_2+\|K-K_{[H]}\|_2
		\le\varepsilon^2$.
		
		Let $u\in L^2(\mu)$ and write $(u\otimes\bar u)(x,y)=u(x)\overline{u(y)}$.
		By Fubini's theorem,
		\[
		\begin{aligned}
			\langle V_n\otimes\overline{V_n},u\otimes\bar u\rangle
			=\left(\int_X V_n\bar u\,d\mu\right)
			\left(\int_X\overline{V_n}u\,d\mu\right)
			=|\langle V_n,u\rangle|^2.
		\end{aligned}
		\] Thus, by Cauchy--Schwarz inequality and $|w|\le1$, we have
		\[
		\begin{aligned}
			|\langle A_S(w),u\rangle|^2
			=\left|\Eav_{n\in S}w(n)\langle V_n,u\rangle\right|^2
			\le \Eav_{n\in S}|\langle V_n,u\rangle|^2
			=\langle K_S,u\otimes\bar u\rangle .
		\end{aligned}
		\]
		Applying this separately to  $S$ and $[H]$ , we obtain
		\[
		\begin{aligned}
			\left|\Eav_{n\in S}|\langle V_n,u\rangle|^2
			-\frac1H\sum_{m=1}^H|\langle V_m,u\rangle|^2\right|
			&=|\langle K_S-K_{[H]},u\otimes\bar u\rangle|\\
			&\le\|K_S-K_{[H]}\|_2\,\|u\otimes\bar u\|_2
			\le\varepsilon^2\|u\|_2^2 .
		\end{aligned}
		\]
		Thus $|\langle A_S(w),u\rangle|\le
		\max_{1\le m\le H}|\langle V_m,u\rangle|
		+\varepsilon\|u\|_2$.
		
		Now take $v=A_B(w)-A_C(w)$. Since $\|A_B(w)\|_2,\|A_C(w)\|_2\le1$,
		we have $\|v\|_2\le2$. Applying the preceding bound with $u=v$ to $B$
		and $C$, we have
		\[
		\|v\|_2^2
		\le |\langle A_B(w),v\rangle|+|\langle A_C(w),v\rangle|
		\le 2\max_{1\le m\le H}|\langle V_m,v\rangle|+4\varepsilon .
		\]
		
		Let $k$ be the step given by
		Theorem~\ref{thm:nilapprox}\textup{(i)} for $g_1,\ldots,g_\ell$,
		and put $r=\max\{1,k\}$.
		Assume \textup{(i)} for basic nilsequences of step at most $r$.
		For any $m\in[H]$, apply Theorem~\ref{thm:nilapprox}\textup{(i)} with
		$f_0=\overline{V_m}$ to $a_m(n)=\langle V_n,V_m\rangle$,
		which gives a basic $k$-step nilsequence $\xi_m$ satisfying
		$\limsup_N\Eav_{n\in\Lambda_N}|a_m(n)-\xi_m(n)|^2\le\varepsilon^2$
		for every F\o lner sequence $\Lambda$. By \textup{(i)}, there exists $c_m\in\mathbb C$ such that
		$\Eav_{n\in\Lambda_N}w(n)\xi_m(n)\to c_m$
		for every F\o lner sequence $\Lambda$ in $\N$. For every nonempty finite $S$, Cauchy--Schwarz gives
		\[
		\begin{aligned}
			\left|\langle A_S(w),V_m\rangle-\Eav_{n\in S}w(n)\xi_m(n)\right|
			&=\left|\Eav_{n\in S}w(n)\bigl(a_m(n)-\xi_m(n)\bigr)\right|\\
			&\le \left(\Eav_{n\in S}|a_m(n)-\xi_m(n)|^2\right)^{1/2}.
		\end{aligned}
		\]
		Since $\Eav_{n\in\Lambda_N}w(n)\xi_m(n)\to c_m$, the preceding estimate
		gives $\limsup_N|\langle A_{\Lambda_N}(w),V_m\rangle-c_m|\le\varepsilon$.
		Apply this to $\Phi$ and $\Theta$. Since $[H]$ is finite, for all
		sufficiently large $N,M$ and every $m\in[H]$,
		\[
		|\langle v,V_m\rangle|
		\le |\langle A_B(w),V_m\rangle-c_m|
		+|\langle A_C(w),V_m\rangle-c_m|
		\le 2\varepsilon+2\varepsilon=4\varepsilon .
		\]
		Hence $\|v\|_2^2\le 2(4\varepsilon)+4\varepsilon=12\varepsilon$.
		Taking $\Theta=\Phi$ proves the Cauchy criterion in $L^2(\mu)$.
		Taking arbitrary $\Phi,\Theta$ and letting $\varepsilon\downarrow0$
		shows that their limits agree. 
	\end{proof}


\begin{thebibliography}{99}
		
		\bibitem{AH2026}
		J.~Andreevski and F.~Hern\'andez,
		\emph{On the structure of polynomial multicorrelation sequences arising from
			nilpotent actions},
		preprint, 2026.
		\href{https://arxiv.org/abs/2610.22076v1}{arXiv:2610.22076v1}.
		
		\bibitem{Austin2010}
		T.~Austin,
		\emph{On the norm convergence of non-conventional ergodic averages},
		Ergodic Theory Dynam. Systems \textbf{30} (2010), no.~2, 321--338.
		\href{https://doi.org/10.1017/S014338570900011X}{doi:10.1017/S014338570900011X}.
		
		\bibitem{Bergelson1987}
		V.~Bergelson,
		\emph{Weakly mixing PET},
		Ergodic Theory Dynam. Systems \textbf{7} (1987), no.~3, 337--349.
		\href{https://doi.org/10.1017/S0143385700004090}{doi:10.1017/S0143385700004090}.
		
		\bibitem{BergICM}
		V.~Bergelson,
		\emph{Ergodic Ramsey theory: a dynamical approach to static theorems},
		in \emph{Proceedings of the International Congress of Mathematicians, Madrid 2006},
		Vol.~II, European Mathematical Society, Z\"urich, 2006, pp.~1655--1678.
		\href{https://doi.org/10.4171/022-2/79}{doi:10.4171/022-2/79}.
		
		\bibitem{BH1996}
		V.~Bergelson and I.~J.~H\aa land,
		\emph{Sets of recurrence and generalized polynomials},
		in \emph{Convergence in Ergodic Theory and Probability} (Columbus, OH, 1993),
		V.~Bergelson, P.~March and J.~Rosenblatt (eds.), Ohio State Univ. Math. Res. Inst.
		Publ., vol.~5, de Gruyter, Berlin, 1996, pp.~91--110.
		\href{https://doi.org/10.1515/9783110889383.91}{doi:10.1515/9783110889383.91}.
		
		\bibitem{BHM2006}
		V.~Bergelson, I.~J.~H\aa land Knutson and R.~McCutcheon,
		\emph{IP-systems, generalized polynomials and recurrence},
		Ergodic Theory Dynam. Systems \textbf{26} (2006), no.~4, 999--1019.
		\href{https://doi.org/10.1017/S0143385706000010}{doi:10.1017/S0143385706000010}.
		
		\bibitem{BHK}
		V.~Bergelson, B.~Host and B.~Kra,
		\emph{Multiple recurrence and nilsequences},
		with an appendix by I.~Ruzsa, Invent. Math. \textbf{160} (2005), no.~2, 261--303.
		\href{https://doi.org/10.1007/s00222-004-0428-6}{doi:10.1007/s00222-004-0428-6}.
		
		\bibitem{BL2002}
		V.~Bergelson and A.~Leibman,
		\emph{A nilpotent Roth theorem},
		Invent. Math. \textbf{147} (2002), no.~2, 429--470.
		\href{https://doi.org/10.1007/s002220100179}{doi:10.1007/s002220100179}.
		
		\bibitem{BLfailure}
		V.~Bergelson and A.~Leibman,
		\emph{Failure of the Roth theorem for solvable groups of exponential growth},
		Ergodic Theory Dynam. Systems \textbf{24} (2004), no.~1, 45--53.
		\href{https://doi.org/10.1017/S0143385703000427}{doi:10.1017/S0143385703000427}.
		
		\bibitem{BL}
		V.~Bergelson and A.~Leibman,
		\emph{Distribution of values of bounded generalized polynomials},
		Acta Math. \textbf{198} (2007), no.~2, 155--230.
		\href{https://doi.org/10.1007/s11511-007-0015-y}{doi:10.1007/s11511-007-0015-y}.
		
		\bibitem{BLS2016}
		V.~Bergelson, A.~Leibman and Y.~Son,
		\emph{Joint ergodicity along generalized linear functions},
		Ergodic Theory Dynam. Systems \textbf{36} (2016), no.~7, 2044--2075.
		\href{https://doi.org/10.1017/etds.2015.11}{doi:10.1017/etds.2015.11}.
		
		\bibitem{BMGP}
		V.~Bergelson and R.~McCutcheon,
		\emph{Idempotent ultrafilters, multiple weak mixing and Szemer\'edi's theorem for
			generalized polynomials},
		J. Anal. Math. \textbf{111} (2010), 77--130.
		\href{https://doi.org/10.1007/s11854-010-0013-4}{doi:10.1007/s11854-010-0013-4}.
		
		\bibitem{CFH2011}
		Q.~Chu, N.~Frantzikinakis and B.~Host,
		\emph{Ergodic averages of commuting transformations with distinct degree polynomial
			iterates},
		Proc. Lond. Math. Soc. (3) \textbf{102} (2011), no.~5, 801--842.
		\href{https://doi.org/10.1112/plms/pdq037}{doi:10.1112/plms/pdq037}.
		
		\bibitem{CL1984}
		J.-P.~Conze and E.~Lesigne,
		\emph{Th\'eor\`emes ergodiques pour des mesures diagonales},
		Bull. Soc. Math. France \textbf{112} (1984), no.~2, 143--175.
		\href{https://doi.org/10.24033/bsmf.2003}{doi:10.24033/bsmf.2003}.
		
		\bibitem{DFKS2024}
		S.~Donoso, A.~Ferr\'e Moragues, A.~Koutsogiannis and W.~Sun,
		\emph{Decomposition of multicorrelation sequences and joint ergodicity},
		Ergodic Theory Dynam. Systems \textbf{44} (2024), no.~2, 432--480.
		\href{https://doi.org/10.1017/etds.2023.30}{doi:10.1017/etds.2023.30}.
		
		\bibitem{EKN}
		N.~Edeko, H.~Kreidler and R.~Nagel,
		\emph{A dynamical proof of the van der Corput inequality},
		Dyn. Syst. \textbf{37} (2022), no.~4, 648--665.
		\href{https://doi.org/10.1080/14689367.2022.2100244}{doi:10.1080/14689367.2022.2100244}.
		
		\bibitem{Fcorr}
		N.~Frantzikinakis,
		\emph{Multiple correlation sequences and nilsequences},
		Invent. Math. \textbf{202} (2015), no.~2, 875--892.
		\href{https://doi.org/10.1007/s00222-015-0579-7}{doi:10.1007/s00222-015-0579-7}.
		
		\bibitem{F}
		N.~Frantzikinakis,
		\emph{Some open problems on multiple ergodic averages},
		Bull. Hellenic Math. Soc. \textbf{60} (2016), 41--90.
		
		\bibitem{FH}
		N.~Frantzikinakis and B.~Host,
		\emph{Weighted multiple ergodic averages and correlation sequences},
		Ergodic Theory Dynam. Systems \textbf{38} (2018), no.~1, 81--142.
		\href{https://doi.org/10.1017/etds.2016.19}{doi:10.1017/etds.2016.19}.
		
		
		\bibitem{FK2005}
		N.~Frantzikinakis and B.~Kra,
		\emph{Convergence of multiple ergodic averages for some commuting transformations},
		Ergodic Theory Dynam. Systems \textbf{25} (2005), no.~3, 799--809.
		\href{https://doi.org/10.1017/S0143385704000616}{doi:10.1017/S0143385704000616}.
		
		\bibitem{FK2025}
		N.~Frantzikinakis and B.~Kuca,
		\emph{Joint ergodicity for commuting transformations and applications
			to polynomial sequences},
		Invent. Math. \textbf{239} (2025), no.~2, 621--706.
		\href{https://doi.org/10.1007/s00222-024-01313-w}{doi:10.1007/s00222-024-01313-w}.
		
		\bibitem{Furstenberg1977}
		H.~Furstenberg,
		\emph{Ergodic behavior of diagonal measures and a theorem of Szemer\'edi on
			arithmetic progressions},
		J. Anal. Math. \textbf{31} (1977), 204--256.
		\href{https://doi.org/10.1007/BF02813304}{doi:10.1007/BF02813304}.
		
		\bibitem{FW1996}
		H.~Furstenberg and B.~Weiss,
		\emph{A mean ergodic theorem for $(1/N)\sum_{n=1}^{N}f(T^nx)g(T^{n^2}x)$},
		in \emph{Convergence in Ergodic Theory and Probability} (Columbus, OH, 1993),
		V.~Bergelson, P.~March and J.~Rosenblatt (eds.), Ohio State Univ. Math. Res. Inst.
		Publ., vol.~5, de Gruyter, Berlin, 1996, pp.~193--228.
		\href{https://doi.org/10.1515/9783110889383.193}{doi:10.1515/9783110889383.193}.
		
		\bibitem{GT}
		B.~Green and T.~Tao,
		\emph{The quantitative behaviour of polynomial orbits on nilmanifolds},
		Ann. of Math. (2) \textbf{175} (2012), no.~2, 465--540.
		\href{https://doi.org/10.4007/annals.2012.175.2.2}{doi:10.4007/annals.2012.175.2.2}.
		
		\bibitem{Haland1993}
		I.~J.~H\aa land,
		\emph{Uniform distribution of generalized polynomials},
		J. Number Theory \textbf{45} (1993), no.~3, 327--366.
		\href{https://doi.org/10.1006/jnth.1993.1082}{doi:10.1006/jnth.1993.1082}.
		
		\bibitem{Host2009}
		B.~Host,
		\emph{Ergodic seminorms for commuting transformations and applications},
		Studia Math. \textbf{195} (2009), no.~1, 31--49.
		\href{https://doi.org/10.4064/sm195-1-3}{doi:10.4064/sm195-1-3}.
		
		\bibitem{HKstructure2005}
		B.~Host and B.~Kra,
		\emph{Nonconventional ergodic averages and nilmanifolds},
		Ann. of Math. (2) \textbf{161} (2005), no.~1, 397--488.
		\href{https://doi.org/10.4007/annals.2005.161.397}{doi:10.4007/annals.2005.161.397}.
		
		\bibitem{HKpolynomial2005}
		B.~Host and B.~Kra,
		\emph{Convergence of polynomial ergodic averages},
		Israel J. Math. \textbf{149} (2005), 1--19.
		\href{https://doi.org/10.1007/BF02772534}{doi:10.1007/BF02772534}.
		
		\bibitem{HKseq}
		B.~Host and B.~Kra,
		\emph{Uniformity seminorms on $\ell^\infty$ and applications},
		J. Anal. Math. \textbf{108} (2009), 219--276.
		\href{https://doi.org/10.1007/s11854-009-0024-1}{doi:10.1007/s11854-009-0024-1}.
		
		\bibitem{HKbook}
		B.~Host and B.~Kra,
		\emph{Nilpotent structures in ergodic theory},
		Mathematical Surveys and Monographs, vol.~236, American Mathematical Society,
		Providence, RI, 2018.
		\href{https://doi.org/10.1090/surv/236}{doi:10.1090/surv/236}.
		\bibitem{HSY2019}
		W.~Huang, S.~Shao and X.~Ye,
		\emph{Topological correspondence of multiple ergodic averages of nilpotent
			group actions},
		J. Anal. Math. \textbf{138} (2019), no.~2, 687--715.
		\href{https://doi.org/10.1007/s11854-019-0036-4}{doi:10.1007/s11854-019-0036-4}.
		
		\bibitem{Kouts}
		A.~Koutsogiannis,
		\emph{Integer part polynomial correlation sequences},
		Ergodic Theory Dynam. Systems \textbf{38} (2018), no.~4, 1525--1542.
		\href{https://doi.org/10.1017/etds.2016.67}{doi:10.1017/etds.2016.67}.
		
		\bibitem{KKS2026}
		A.~Koutsogiannis, B.~Kuca and W.~Sun,
		\emph{Structure of 2-step nilpotent ergodic averages for distinct-degree
			polynomials},
		preprint, 2026.
		\href{https://arxiv.org/abs/2607.29368v2}{arXiv:2607.29368v2}.
		
		\bibitem{KLMR}
		A.~Koutsogiannis, A.~N.~Le, J.~Moreira and F.~K.~Richter,
		\emph{Structure of multicorrelation sequences with integer part polynomial iterates
			along primes},
		Proc. Amer. Math. Soc. \textbf{149} (2021), no.~1, 209--216.
		\href{https://doi.org/10.1090/proc/15185}{doi:10.1090/proc/15185}.
		
		\bibitem{KMPWW}
		D.~Kosz, M.~Mirek, S.~Peluse, R.~Wan and J.~Wright,
		\emph{The multilinear circle method and a question of Bergelson},
		\href{https://annals.math.princeton.edu/articles/22833}{Ann. of Math. (2)},
		to appear.
		
		\bibitem{K}
		B.~Kuca,
		\emph{Joint ergodicity -- 40 years on},
		preprint, 2026.
		\href{https://arxiv.org/abs/2603.18974v1}{arXiv:2603.18974v1}.
		
		\bibitem{Leibman1998}
		A.~Leibman,
		\emph{Multiple recurrence theorem for measure preserving actions of
			a nilpotent group},
		Geom. Funct. Anal. \textbf{8} (1998), no.~5, 853--931.
		\href{https://doi.org/10.1007/s000390050077}{doi:10.1007/s000390050077}.
		
		\bibitem{Leibman2005convergence}
		A.~Leibman,
		\emph{Convergence of multiple ergodic averages along polynomials of several
			variables},
		Israel J. Math. \textbf{146} (2005), 303--315.
		\href{https://doi.org/10.1007/BF02773538}{doi:10.1007/BF02773538}.
		
		\bibitem{Lpoly}
		A.~Leibman,
		\emph{Multiple polynomial correlation sequences and nilsequences},
		Ergodic Theory Dynam. Systems \textbf{30} (2010), no.~3, 841--854.
		\href{https://doi.org/10.1017/S0143385709000303}{doi:10.1017/S0143385709000303}.
		
		\bibitem{Lcanonical2012}
		A.~Leibman,
		\emph{A canonical form and the distribution of values of generalized polynomials},
		Israel J. Math. \textbf{188} (2012), 131--176.
		\href{https://doi.org/10.1007/s11856-011-0097-2}{doi:10.1007/s11856-011-0097-2}.
		
		\bibitem{Lnil}
		A.~Leibman,
		\emph{Nilsequences, null-sequences, and multiple correlation sequences},
		Ergodic Theory Dynam. Systems \textbf{35} (2015), no.~1, 176--191.
		\href{https://doi.org/10.1017/etds.2013.36}{doi:10.1017/etds.2013.36}.
		
		\bibitem{Milnor}
		J.~Milnor,
		\emph{Growth of finitely generated solvable groups},
		J. Differential Geom. \textbf{2} (1968), 447--449.
		\href{https://doi.org/10.4310/jdg/1214428659}{doi:10.4310/jdg/1214428659}.
		
		\bibitem{Tao2008}
		T.~Tao,
		\emph{Norm convergence of multiple ergodic averages for commuting transformations},
		Ergodic Theory Dynam. Systems \textbf{28} (2008), no.~2, 657--688.
		\href{https://doi.org/10.1017/S0143385708000011}{doi:10.1017/S0143385708000011}.
		
		\bibitem{Tao}
		T.~Tao,
		\href{https://terrytao.wordpress.com/2012/10/25/walshs-ergodic-theorem-metastability-and-external-cauchy-convergence/}{\emph{Walsh's ergodic theorem, metastability, and external Cauchy convergence}},
		\emph{What's new}, 25 October 2012.
		
		\bibitem{Tointon}
		M.~C.~H.~Tointon,
		\emph{Recurrence and non-uniformity of bracket polynomials},
		Online J. Anal. Comb. \textbf{9} (2014), paper no.~5, 1--36.
		\href{https://doi.org/10.61091/ojac-905}{doi:10.61091/ojac-905}.
		
		\bibitem{Towsner2009}
		H.~Towsner,
		\emph{Convergence of diagonal ergodic averages},
		Ergodic Theory Dynam. Systems \textbf{29} (2009), no.~4, 1309--1326.
		\href{https://doi.org/10.1017/S0143385708000722}{doi:10.1017/S0143385708000722}.
		
		\bibitem{Walsh}
		M.~N.~Walsh,
		\emph{Norm convergence of nilpotent ergodic averages},
		Ann. of Math. (2) \textbf{175} (2012), no.~3, 1667--1688.
		\href{https://doi.org/10.4007/annals.2012.175.3.15}{doi:10.4007/annals.2012.175.3.15}.
		
		\bibitem{Wolf}
		J.~A.~Wolf,
		\emph{Growth of finitely generated solvable groups and curvature of Riemannian
			manifolds},
		J. Differential Geom. \textbf{2} (1968), 421--446.
		\href{https://doi.org/10.4310/jdg/1214428658}{doi:10.4310/jdg/1214428658}.
		
		\bibitem{Ziegler2007}
		T.~Ziegler,
		\emph{Universal characteristic factors and Furstenberg averages},
		J. Amer. Math. Soc. \textbf{20} (2007), no.~1, 53--97.
		\href{https://doi.org/10.1090/S0894-0347-06-00532-7}{doi:10.1090/S0894-0347-06-00532-7}.
		
		\bibitem{ZK2016}
		P.~Zorin-Kranich,
		\emph{Norm convergence of multiple ergodic averages on amenable groups},
		J. Anal. Math. \textbf{130} (2016), 219--241.
		\href{https://doi.org/10.1007/s11854-016-0035-7}{doi:10.1007/s11854-016-0035-7}.
		
	\end{thebibliography}
\end{document}